\documentclass[12pt]{article}
\usepackage[T1]{fontenc}
\usepackage{amsmath,amssymb,amsthm,mathtools}
\usepackage{lmodern}
\usepackage{geometry}
\usepackage{hyperref}
\usepackage{indentfirst}
\usepackage{microtype}

\newtheorem{theorem}{Theorem}
\newtheorem{lemma}[theorem]{Lemma}
\newtheorem{proposition}[theorem]{Proposition}
\theoremstyle{definition}
\newtheorem{assumption}{Assumption}

\title{An Explicit Conditional Height Bound\\
for Perfect Cuboids}
\author{Valery Asiryan\\[3pt]
\small \texttt{asiryanvalery@gmail.com}}
\date{\small January 3, 2027}

\begin{document}

\maketitle

\begin{abstract}
Let $c$ denote the space diagonal of a primitive perfect cuboid.
Under Sato's classification of curves of geometric genus at most
one and the stated hypotheses on Witt vectors and simultaneous
specialization, we prove
\[
 c<T_2(4.4\cdot10^{74})<T_3(248)<2\uparrow\uparrow7,\qquad
 T_0(u)=u,\quad T_{j+1}(u)=2^{T_j(u)} .
\]
If the bound fails, we construct an integral matrix acting on ternary forms
of degree $D=432\cdot10^{52}$. Restriction to a pencil of lines keeps
each row system below $2D+300$ integer variables. Sernau's height
bound for plane curves gives full column rank over~$\mathbb Q$.
We impose normal orders along 48 exceptional curves and 32 conics on
the resolved cuboid surface. A determinant eliminates the higher
slots of length-$13$ Witt vectors. Simultaneous specialization then
gives a nonzero kernel vector modulo arbitrarily large primes,
a contradiction.
\medskip


\end{abstract}

\section{Introduction and main theorem}\label{sec:introduction}

A perfect cuboid is a rectangular box whose edges $a_i$, face diagonals
$b_i$ and space diagonal $c$ have positive integral lengths. We take
$b_i$ perpendicular to $a_i$. These lengths give a point on
$\bar S\subset\mathbb P^6_{\mathbb Q}$ defined by
\begin{equation}\label{eq:cuboid}
 a_i^2+b_i^2=c^2\quad (1\le i\le 3),\qquad
 a_1^2+a_2^2+a_3^2=c^2.
\end{equation}
Primitivity of the seven lengths is equivalent to $\gcd(a_1,a_2,a_3)=1$,
since a prime dividing the edges divides all four diagonals. Every rational
point with all coordinates nonzero gives a primitive cuboid after
clearing denominators, taking absolute values and dividing by their
greatest common divisor. We call such points nondegenerate.

Van Luijk found 32 conics and 60 curves of genus one on $\bar S$
\cite[eq.~(36)]{vanLuijk}. Stoll and Testa \cite[Question~7.5]{StollTesta}
asked whether their strict transforms and the exceptional curves
exhaust the curves of geometric genus at most one on the resolution.
We use Sato's equivalent classification on $\bar S$
\cite[Theorem~2]{Sato}. Corollary~3 there deduces finiteness of the
nondegenerate rational points under Bombieri--Lang. We seek an
explicit bound for their primitive coordinates.

For $u\ge0$ put $T_0(u)=u$ and $T_{j+1}(u)=2^{T_j(u)}$.
We write $2\uparrow\uparrow m=T_m(1)$ for a tower of $m$ twos.
All logarithms without subscripts are natural.

\begin{theorem}\label{thm:main}
Assume Sato's classification \cite[Theorem~2]{Sato} and
Assumptions~\ref{ass:witt} and~\ref{ass:chain} below.
Then every primitive perfect cuboid satisfies
\[
                  c<T_2(4.4\cdot10^{74})<T_3(248)<2\uparrow\uparrow7.
\]
\end{theorem}

We use the effective Mordell theorem for plane models and
intermediate results of the one-denominator argument in
\cite{Sernau}. The application to cuboids and the numerical
estimates here have not been formalized in Lean.

\subsection{Plan of the proof}
Write $x=(a_1^2,a_2^2,a_3^2)$ and $H=\log c$.
Throughout the proof we suppose for a contradiction that
$c\ge T_2(4.4\cdot10^{74})$. Fix
\begin{equation}\label{eq:constants}
 \begin{gathered}
 D=432\cdot10^{52},\qquad b=211000000,\qquad
 \rho=D^{-b}H,\qquad Q=D^{b+2},\qquad k=D^8Q,\\
 \log_2 H\ge4.4\cdot10^{74}-1,\qquad
 H>D^{10^{17}},\qquad \rho>D^{100}.
 \end{gathered}
\end{equation}
The last two inequalities follow from $D<2^{182}$.
Section~\ref{sec:variable} excludes equations of degree $D$ and small
height at $x$. This gives full column rank over $\mathbb Q$ for
the matrix of Section~\ref{sec:pencil}. Its columns correspond to
ternary monomials of degree $D$, but each row uses only the $D+1$
coefficients of a restriction to a line.

Section~\ref{sec:chains} gives a common prime $p$ for all row systems
at which a chosen maximal minor stays nonzero. A section on the surface
and elimination in the higher Witt components
(Sections~\ref{sec:geometry} and~\ref{sec:elimination}) give a common
equation over $\overline{\mathbb F}_p$. In Section~\ref{sec:arithmetic}
two rounds using one integer division per row put its nonzero
coefficient vector in the kernel modulo $p$.

\subsection{Arithmetic inputs and conventions}
We use the absolute logarithmic Weil height $h$
\cite[Sections~1.4--1.5]{BombieriGubler}.
For $m/n$ in lowest terms with $n>0$, $h(m/n)=\log\max(|m|,n)$.
Write $\|F\|_1,\|F\|_\infty$ for the sum and maximum of the absolute
values of the coefficients of $F$. We distinguish Witt ring operations
from operations on the slots.

\begin{assumption}[Witt calculus and preliminary elimination]\label{ass:witt}
We use the degree, energy and translation rules of
\cite[Section~6.2]{V} and \cite[Section~2.3]{W}, and the coordinate
and symbol rules for smooth lifts in \cite[Sections~12.1 and~12.3]{V}.
For preliminary elimination we use the following statement for
each fixed $A>0$ and all sufficiently large $p$. For a nonzero
polynomial of weight at most $Ap^{12}$ on two length-$13$ Witt
vectors, the base pairs of points of index at least $p^{12}$
lie on a proper plane curve. Here index is the least weight of
a nonzero term after Witt translation to the point. This is
the case $s=13$, $b=2$, $\delta=1$ in the notation of \cite[Lemma~3.4]{W}.
\end{assumption}

Put $K=\overline{\mathbb F}_p$, $n=13$ and $P=p^{12}$. For a
tuple $X$ of $p$-typical Witt vectors over a $K$-algebra write
$X_{i,j}=(X_i)_j$ and $X^{(j)}=(X_{i,j})_i$. Slot $j$ has weight
$p^j$ and energy $jp^j$ for $0\le j<n$. For either grading we
add on monomials and take the maximum on polynomials.

We write $\mathcal L$ for the three coordinate forms, the three
pair sums and the sum of all three coordinates in $X=(X_1,X_2,X_3)$.
Put $M(X)=\prod_{L\in\mathcal L}L(X)$. A distinguished triple
consists of two forms on disjoint supports together with their sum.
Thus there are six such triples.

\section{A height estimate with variable coefficients}\label{sec:variable}

By \cite[Theorem~2]{Sato}, no geometrically integral curve of geometric
genus at most one on $\bar S_{\overline{\mathbb Q}}$ contains the cuboid point
$\mathcal P=(c:a_1:a_2:a_3:b_1:b_2:b_3)$. Indeed, among the 92 curves
listed there the coordinate sections have a zero coordinate. The others
force $a_j=\pm a_k$ for $j\ne k$ or $a_j=\pm\sqrt{-1}\,c$. These would give an
irrational face diagonal or a nonreal edge, respectively.

\begin{proposition}\label{prop:variable}
Assume Sato's classification and the lower bound on $H$ in
\eqref{eq:constants}. No nonzero integral ternary form $B$
of degree $D$ satisfies
\[
             B(x)=0,\qquad \log\|B\|_\infty\le D^{10}\rho .
\]
\end{proposition}

\begin{proof}
Suppose such a form exists. Using $c,a_i,b_i$ also as homogeneous
coordinates, put $\Psi=B(a_1^2,a_2^2,a_3^2)$. This form vanishes at
$\mathcal P$ and has $h_*=\log\|\Psi\|_1\le D^{10}\rho+3\log D$.
The map to the plane of squared edges is surjective over
$\overline{\mathbb Q}$ by taking square roots of the three coordinates,
their pair sums and their total. Thus $\Psi$ does not vanish identically on $\bar S$.

Over $\overline{\mathbb Q}[c,a_1,a_2]$ the homogeneous coordinate ring
of $\bar S$ is free of rank 16 by the four monic equations adjoining
square roots of
\[
 c^2-a_1^2-a_2^2,\qquad c^2-a_1^2,\qquad c^2-a_2^2,\qquad a_1^2+a_2^2.
\]
These square classes are independent over the fraction field, as
seen at the first quadric and the linear factors $c-a_1$, $c-a_2$,
$a_1+\sqrt{-1}\,a_2$, respectively. By freeness the ring embeds in its
generic algebra, a field. Thus $\bar S$ is an integral complete
intersection of degree 16. Adjoining $\Psi$ to the regular sequence
of monic quadrics gives a complete intersection
$C=\bar S\cap\{\Psi=0\}$ of pure dimension one and degree $d_0=32D$.

Fix $i$ and a reduced geometric component $C_0$ of $C$ through
$\mathcal P$. Map its affine part $c\ne0$ to the plane with
coordinates $U,V$ by $u=a_i/c$, $v=\ell/c$, where
$\ell=\sum_{j=1}^6t^{j-1}y_j$, $y=(a_1,a_2,a_3,b_1,b_2,b_3)$ and
$1\le t\le6d_0^2$ is integral. If $u$ is nonconstant, its geometric
generic fiber has at most $d_0$ points by the pencil $a_i-Uc=0$.
Choose $t$ so that $v$ separates them. Each pair excludes at most
five choices since the affine tuples differ. Thus $(u,v)$ is
birational on $C_0$ by separability. If $u$ is constant, separate two
affine points in the same way, giving a vertical line as image closure.

We compute an equation using all of $C$. Its Koszul resolution
\cite[Tag~062F]{Stacks} gives the Hilbert series
$(1+z)^4(1+z+\cdots+z^{2D-1})/(1-z)^2$. At $m=64D$ the coefficient
is at most $32D(m+1)<\binom{m+2}2$. Thus the degree-$m$ monomials in
$c,a_i,\ell$ are dependent modulo the ideal of $C$.

In the ambient monomial basis of size $N=\binom{m+6}6$ take a basis
of the degree-$m$ ideal part from monomial multiples of the five
equations. Append the substituted monomials until the first dependence.
All entries are bounded in modulus by
$B_0=4\exp(h_*)\bigl(6(6d_0^2)^5\bigr)^m$.
By Cramer's rule on a nonzero pivot minor, the relation has integral
coefficients of modulus at most $(NB_0)^N$, with a nonzero coefficient
on the last monomial.
Dehomogenizing gives $0\ne G(U,V)\in\mathbb Z[U,V]$ vanishing on
the affine image, with $\|G\|_1\le(m+2)^2(NB_0)^N$. Since
$N\le(65D)^6<D^9$ and $\log B_0<h_*+D^3$,
$\log\|G\|_1<D^{14}(1+h_*)$.

Choose a primitive irreducible integral factor $F$ of $G$ vanishing
on the image of $C_0$. Substituting $(U,V)=(w,w^{m+1})$ preserves
coefficient norms through degree $m$ since the monomials remain
distinct. The resulting degrees are at most $m(m+1)$. For nonzero
$f\in\mathbb Z[w]$, Jensen's formula and the product over roots give
$1\le \operatorname{Mah}(f)\le\|f\|_1\le2^{\deg f}\operatorname{Mah}(f)$ for the Mahler measure
\cite[eqs.~(4)--(5)]{Mahler}. Multiplicativity and Gauss's lemma give
\[
 \log\|F\|_1\le m(m+1)\log 2+\log\|G\|_1<D^{16}(1+h_*).
\]

If $F$ is independent of $V$, the rational root theorem gives
$h(u(\mathcal P))\le\log\|F\|_1$. If $F$ depends on $V$ but is
geometrically reducible, its distinct geometric factors form one
Galois orbit. The rational image of $\mathcal P$ lies on all of them,
so $F=F_V=0$ there. Thus $E=\operatorname{Res}_V(F,F_V)$ vanishes at
$u(\mathcal P)$ by the Sylvester determinant, even if leading
coefficients vanish. Irreducibility over $\mathbb Q(U)$ and separability
give $E\ne0$, and $\|E\|_1\le(2m)!(m\|F\|_1)^{2m}$. Removing powers of
$U$ since $u(\mathcal P)\ne0$, the rational root theorem yields
$h(u(\mathcal P))<D^{20}(1+h_*)$.

Otherwise $F$ is absolutely irreducible and depends on $V$. Its curve
is the nonvertical image closure of $C_0$, so the projection is
birational. The smooth projective model has genus at least two by
the classification. We have $F(u,v)=0$, $u$ is transcendental over
$\overline{\mathbb Q}$, and $u,v$ generate $\overline{\mathbb Q}(C_0)$.
Thus the \href{https://github.com/lsernau/abc-lean/blob/6b1a33c1a32933e35fb9584b09ac00f74f4eea16/src/Definitions/Curve/PlaneModel.lean#L21-L34}{plane model conditions} hold. Apply effective Mordell \cite{Sernau},
\href{https://github.com/lsernau/abc-lean/blob/6b1a33c1a32933e35fb9584b09ac00f74f4eea16/src/Theorems/Mordell.lean#L94-L111}{\texttt{Theorems/Mordell.lean}, lines 94--111}
(\href{https://github.com/lsernau/abc-lean/blob/6b1a33c1a32933e35fb9584b09ac00f74f4eea16/src/Theorems/Mordell.lean#L103-L111}{\texttt{mordell\_effective}}), valid also at singular rational points.
Over $\mathbb Q$ the field degree and root discriminant are both one,
and each coefficient has height at most $\log\|F\|_1$.
For $d=\deg F\le64D$ this gives
\[
 h(u(\mathcal P))\le (15d)^{2\cdot10^8}\log\|F\|_1+(15d)^{10^{15}} .
\]
Linearity in $\log\|F\|_1$ matters since $F$ varies with the cuboid.
We have $15d\le960D<D^{135/128}$ by $960^{128}<D^7$ and
$16+(135/128)\cdot2\cdot10^8=210937516<b-100$. Thus in all cases
$h(a_i/c)\le D^{b-100}(1+h_*)+D^{2\cdot10^{15}}$.
By primitivity the three reduced denominators have least common
multiple $c$, giving the contradiction
\[
 H\le\sum_i h(a_i/c)
 \le 3D^{-90}H+3D^{b-100}(1+3\log D)+3D^{2\cdot10^{15}}<H .
\]
\end{proof}

\section{A single matrix for a pencil of lines}\label{sec:pencil}

Take $x_3=\max_i x_i$. Since $\gcd(x_1,x_3)$ and $\gcd(x_2,x_3)$ are
coprime with product dividing $x_3$, we may interchange $x_1,x_2$
to ensure $m=\gcd(x_1,x_3)\le\sqrt{x_3}$. For $1\le j\le3D$ put
\[
 L_j=X_1+jX_3,\qquad q_j=L_j(x),\qquad
 z=(x_2^i x_3^{D-i})_{0\le i\le D},\qquad N_0=D+1 .
\]
Then $q_j/m\ge\sqrt{x_3}\ge c/\sqrt3$ and
$\gcd(q_j/m,q_{j'}/m)\mid j-j'$ since $x_1/m,x_3/m$ are coprime.
Prime by prime, the product of the $q_j/m$ divides their least common
multiple times the product of their pairwise gcds. Hence
\begin{equation}\label{eq:lcm}
 \log\operatorname{lcm}_j q_j
 \ge 3D(H-\tfrac12\log3)-\tbinom{3D}2\log(3D)>(2D+1)H .
\end{equation}

For a ternary form $B$ of degree $D$ let $\beta_j(B)$ be the coefficient vector of
$B(-jZ,Y,Z)$ in the basis $(Y^i Z^{D-i})_{i=0}^D$. This map has
an integral matrix, so it commutes with reduction modulo $p$. For each $j$ choose independent vectors realizing
the successive Euclidean minima of $\Lambda_j=\mathbb Z z+q_j\mathbb Z^{N_0}$.
Form the matrix $\mathcal A$ on ternary forms of degree $D$ with rows
\begin{equation}\label{eq:rows}
 B\longmapsto v\cdot\beta_j(B)
 \quad\text{for each chosen vector }v\text{ with }
 \|v\|_2\le q_j e^{-2\rho}.
\end{equation}

\begin{lemma}\label{lem:rank}
Under the hypotheses of Proposition~\ref{prop:variable},
$\mathcal A$ has rank $\binom{D+2}2$ over $\mathbb Q$.
\end{lemma}
\begin{proof}
Fix $j$ and put $q=q_j$, $\Delta=\operatorname{covol}(\Lambda_j)$.
Let $V$ have rows the $N_0$ chosen vectors $v^{(i)}$ and $f^{(i)}$ be the
cofactor vector of row $i$ multiplied by $q/\Delta$. For $y\in\Lambda_j$,
$f^{(i)}\cdot y=(q/\Delta)\det V[i\leftarrow y]\in q\mathbb Z$, since
every lattice determinant is divisible by $\Delta$. Taking $y=q e_s$
and $y=z$ gives $f^{(i)}\in\mathbb Z^{N_0}$ and $q\mid f^{(i)}\cdot z$.
The parallelepiped volume bound and Minkowski's second theorem
\cite[Theorem~1.3]{Henk}, using the inscribed cube of side
$2/\sqrt{N_0}$ in the unit ball, give
\[
 \|v^{(i)}\|_2\|f^{(i)}\|_2\le(q/\Delta)\prod_s\|v^{(s)}\|_2\le qN_0^{N_0/2}.
\]

Suppose $\ker\mathcal A\ne0$. Since the pairing matrix of the $f^{(i)}$
and $v^{(i)}$ is a nonzero scalar multiple of the identity, the $f^{(i)}$
for omitted rows span the annihilator of the retained vectors.
Restoring the index $j$, we get a nonzero rational solution of
\[
       \beta_j(B)=\sum_{i\ {\rm omitted}}s_{ji}f_j^{(i)}
                      \qquad(1\le j\le3D).
\]
The $f_j^{(i)}$ on the right have norm at most $N_0^{N_0/2}e^{2\rho}<e^{4\rho}$
by the cutoff in \eqref{eq:rows}, and the left-hand entries have
modulus at most $(3D)^D<e^{4\rho}$. For rank $s\le3DN_0<D^3$,
adjoining one column to $s$ independent columns gives by minors a
nonzero integral solution of logarithmic sup norm at most
$\log(s!)+4s\rho<D^{10}\rho$. Its $B$ is nonzero by independence of
the $f_j^{(i)}$ for each $j$.

Now $B(x)\equiv\beta_j(B)\cdot z\equiv0\bmod q_j$ for every $j$.
Since $|B(x)|\le\binom{D+2}2\exp(2DH+D^{10}\rho)$, \eqref{eq:lcm}
forces $B(x)=0$, contrary to Proposition~\ref{prop:variable}.
\end{proof}

By Lemma~\ref{lem:rank} fix a square submatrix of full size with
determinant $\Delta_0\ne0$. For each row with vector
$v=(v_i)_{i=0}^D$ and $q=q_j$, \eqref{eq:rows} and $v\in\Lambda_j$ give integer lifts
\begin{equation}\label{eq:lifts}
 v_i=u z_i+q \widetilde w_i,\qquad 0\le u<q,\qquad
 |\widetilde w_i|\le1+\exp(2DH)\qquad(0\le i\le D).
\end{equation}
Fix all these choices independently of $p$.

\section{Vanishing chains at a common prime}\label{sec:chains}

The order of choices matters. We choose $t$ before specifying
the integral solutions, then one prime $p$ for the whole finite
list. Arbitrarily large primes for each solution separately would
not suffice. Paths in this section refer to
\href{https://github.com/lsernau/abc-lean/tree/6b1a33c1a32933e35fb9584b09ac00f74f4eea16/src/New/WittVanishing}{\texttt{New/WittVanishing}} in \cite{Sernau} unless otherwise indicated.

\subsection{Systems and the rule for a chain}\label{sec:chain-interface}

Fix $M,t\in\mathbb Z_{>0}$, $n=13$, $s=2$ and $k$ as in
\eqref{eq:constants}. We use the following case of
\href{https://github.com/lsernau/abc-lean/blob/6b1a33c1a32933e35fb9584b09ac00f74f4eea16/src/New/WittVanishing/OneDenominator/Defs.lean#L120-L143}{\texttt{PolynomialSystem}} and \href{https://github.com/lsernau/abc-lean/blob/6b1a33c1a32933e35fb9584b09ac00f74f4eea16/src/New/WittVanishing/OneDenominator/Defs.lean#L200-L216}{\texttt{IsSolution}}
(\href{https://github.com/lsernau/abc-lean/blob/6b1a33c1a32933e35fb9584b09ac00f74f4eea16/src/New/WittVanishing/OneDenominator/Defs.lean#L120-L216}{\texttt{OneDenominator/Defs}}). An admissible system has $m$
integral variables $Y_l$ with positive integer weights $c_l$
and prescribed values $y_l\in\mathbb Z$ satisfying
\[
  c_l+2c_M\le k,\qquad |y_l|\le\exp(1)t^{c_l}.
\]
These include $U$ of weight one and value $t$, and $\Gamma,M_*$
of weight $c_M$ and values $1,M$. The remaining entries are $w,w^{-1}$
of values $M,1/M$. The projective pair for $w$ is $(\Gamma:M_*)$.
Only $w$ is inverted, so the homogeneous denominator $\Gamma M_*$
has weight $2c_M$ and value $M$, and the subproducts $1,w$ have
norm one. The system specifies at most $m$ integral polynomial
relations, padded with zeros. Each vanishes at the prescribed values
and has degree at most $k$ and $\ell^1$-norm at most $2^k$.
There are no extra coefficient parameters, so $\Lambda=0$ in the source.

A chain at $p$ gives a commutative $K$-algebra $S_{\rm ch}$, a $K$-algebra
map $\pi:S_{\rm ch}\to K$ and values in $W_n(S_{\rm ch})$ for the entries, denoted
by the same symbols, with $ww^{-1}=1$. Each $\mathcal T_i$ for $0\le i\le s$
is a set of pairs $(\nu,h)$ with $h\ge0$ and $\nu$ a real-valued
multiplicative nonarchimedean seminorm on $S_{\rm ch}$ trivial on $K$. For a Witt vector $A$ put
$$
 |A|_\nu=\max_{0\le j<n}p^{-j}\log\nu(A_j),\qquad \log 0=-\infty
$$
for its logarithmic size. Weighted homogeneity
\cite[Section~6.2]{V} bounds the size of a sum by the maximum and
of a product by the sum of the sizes. At every $(\nu,h)\in \mathcal T_i$,
entries have size at most $h$ and relations at most $-kh$.

For $i\in\{0,1\}$ let $Z\in S_{\rm ch}$ be represented by a polynomial of
weight at most $kP$ over $K$ in the slots of the entries. Suppose that for every
$(\nu,h)\in \mathcal T_i$ and $\alpha,\xi\ge0$ we have
\begin{equation}\label{eq:chain-test}
 \left(\forall l\quad |Y_l|_\nu\le(c_l+n)\alpha+\xi\right)
 \quad\Longrightarrow\quad
 \log\nu(U_0^{kP}Z)\le P\big((k-1)\alpha+k\xi\big).
\end{equation}
Then
\begin{equation}\label{eq:chain-out}
      \pi(Z)=0,\qquad
      \log\nu(Z)\le-kPh\quad\text{for all }(\nu,h)\in \mathcal T_{i+1}.
\end{equation}
Only integral variables occur in the premise. In the single chart
of \href{https://github.com/lsernau/abc-lean/blob/6b1a33c1a32933e35fb9584b09ac00f74f4eea16/src/New/WittVanishing/OneDenominator/Defs.lean#L164-L195}{\texttt{OneDenominator/Defs}} and \href{https://github.com/lsernau/abc-lean/blob/6b1a33c1a32933e35fb9584b09ac00f74f4eea16/src/New/WittVanishing/Atlas/Basic.lean#L209-L230}{\texttt{Atlas/Basic}}, the last
ghost component of the multiplier $U^k$ is $U_0^{kP}$ in characteristic
$p$. We multiply the source degrees $p^j/P$ by $P$. The rule applies
on the same chain to all tests, even those chosen after $p$.

\subsection{Scales and simultaneous specialization}

\begin{assumption}[Arithmetic inputs for chains]\label{ass:chain}
We use the one-denominator argument over $\mathbb Q$.

\smallskip
\noindent\textup{(i)} For integers $z_*\ge 2^{21}n$ and real
$J\ge z_*^{2^{21}n}$ there are \href{https://github.com/lsernau/abc-lean/blob/6b1a33c1a32933e35fb9584b09ac00f74f4eea16/src/New/WittVanishing/DigitHeight/Scales.lean#L43-L91}{height scales} with unit $J$ and
integers $L\ge z_*$, $W=L^{32n}\le J$. The ring $\mathbb Z$ admits
\href{https://github.com/lsernau/abc-lean/blob/6b1a33c1a32933e35fb9584b09ac00f74f4eea16/src/New/WittVanishing/Interpolant/Subrings.lean#L36-L45}{small interpolants} if $WJ\ge8$ and $J\ge2(n^2+1)$. If $\log M\le J^2$,
some integer $t_0>0$ prime to $M$ satisfies
$J\le W^4\log t_0\le2J$ (\href{https://github.com/lsernau/abc-lean/blob/6b1a33c1a32933e35fb9584b09ac00f74f4eea16/src/New/WittVanishing/DigitHeight/Scales.lean#L180-L202}{\texttt{DigitHeight/Scales}},
\href{https://github.com/lsernau/abc-lean/blob/6b1a33c1a32933e35fb9584b09ac00f74f4eea16/src/New/WittVanishing/Interpolant/Subrings.lean#L80-L89}{\texttt{Interpolant/Subrings}}).

\smallskip
\noindent\textup{(ii)} Use these data with $t=t_0^\kappa$ and an admissible
solution. The scaled solution has largest denominator $t_0^{k^3\kappa}$.
With $\omega_m=(s+2)(m+1)n=52(m+1)$ its conditions on positive
integers $\kappa,\varepsilon$ are
\begin{align*}
 2^{12}\omega_m&\le k,\qquad
 \max\{2^{113}\omega_m n,k^{19}\}\le\varepsilon,\\
 \varepsilon^{20\omega_m}W^4&\le k^3\kappa\le W^5,\qquad
 \log M\le k\log t-1 .
\end{align*}
See \href{https://github.com/lsernau/abc-lean/blob/6b1a33c1a32933e35fb9584b09ac00f74f4eea16/src/New/WittVanishing/FiltrationLiouville/Points.lean#L43-L68}{\texttt{FiltrationLiouville/Points}, lines 43--68}, and
\href{https://github.com/lsernau/abc-lean/blob/6b1a33c1a32933e35fb9584b09ac00f74f4eea16/src/New/WittVanishing/OneDenominator/SolutionAtPrime.lean#L191-L215}{\texttt{OneDenominator/SolutionAtPrime}, lines 191--215}.

A stage consists of an auxiliary integer and a prime with its
$p$-adic map. We use the fixed \href{https://github.com/lsernau/abc-lean/blob/6b1a33c1a32933e35fb9584b09ac00f74f4eea16/src/New/Lift/FiltrationCone/GenericReduction.lean#L48-L52}{\texttt{stageUltrafilter}} over
$\mathbb Q$, independent of the solution, along which $p$ tends to
infinity (\href{https://github.com/lsernau/abc-lean/blob/6b1a33c1a32933e35fb9584b09ac00f74f4eea16/src/New/Lift/FiltrationCone/GenericReduction.lean#L42-L71}{\texttt{New/Lift/FiltrationCone/GenericReduction}, lines
42--71}). All references to almost every stage use this ultrafilter.
For each scaled solution almost every stage admits a full
\href{https://github.com/lsernau/abc-lean/blob/6b1a33c1a32933e35fb9584b09ac00f74f4eea16/src/New/WittVanishing/OneDenominator/Negligible.lean#L109-L119}{\texttt{SolutionWithDuality}} witness, including the integral closure
bound and invertibility of $t,M,t^{k^3}+M^{k^2}$ in $\mathbb Z_p$.

For each witness let $\mathfrak p$ be the prime ideal of the solution
point and $\mathfrak v_s$ the final ideal of cleared numerators.
The ideal $\mathfrak n_s=(\eta\mathfrak v_s)^d$ with
$\eta\notin\mathfrak p$ and $d=2k^2(20k^3+3)^2b_*$ for the positive
degree unit $b_*$ is \href{https://github.com/lsernau/abc-lean/blob/6b1a33c1a32933e35fb9584b09ac00f74f4eea16/src/New/WittVanishing/OneDenominator/Rounds.lean#L127-L142}{generated in degree} $11k^3d$. Slot $j$ contributes
$p^j/P$ times the variable weight, respectively $1,c_l,k^3$ for
homogenizing, integral and graph variables. If the error exponent
$j_*=6\omega_m+7s+2=6\omega_m+16$ satisfies $j_*+2\le10\omega_m$,
then for almost every stage and \emph{every} witness there, all
forms of degree $11k^3d$ in $\mathfrak n_s$ lie in $\mathfrak p$.
See \href{https://github.com/lsernau/abc-lean/blob/6b1a33c1a32933e35fb9584b09ac00f74f4eea16/src/New/WittVanishing/OneDenominator/Negligible.lean#L107-L133}{\texttt{OneDenominator/Negligible}, lines 107--133} and \href{https://github.com/lsernau/abc-lean/blob/6b1a33c1a32933e35fb9584b09ac00f74f4eea16/src/New/WittVanishing/OneDenominator/Negligible.lean#L321-L329}{321--329},
\href{https://github.com/lsernau/abc-lean/blob/6b1a33c1a32933e35fb9584b09ac00f74f4eea16/src/New/WittVanishing/OneDenominator/SolutionAtPrime.lean#L515-L521}{\texttt{SolutionAtPrime}, lines 515--521}, and \href{https://github.com/lsernau/abc-lean/blob/6b1a33c1a32933e35fb9584b09ac00f74f4eea16/src/New/WittVanishing/OneDenominator/Rounds.lean#L296-L324}{\texttt{Rounds},
lines 296--324}, in the same directory.

\smallskip
\noindent\textup{(iii)} For such a witness with $\mathfrak v_s\subseteq\mathfrak p$,
we obtain a chain at the stage prime. We use the construction in
\href{https://github.com/lsernau/abc-lean/blob/6b1a33c1a32933e35fb9584b09ac00f74f4eea16/src/New/WittVanishing/OneDenominator/ReductionToForms.lean#L174-L200}{\texttt{OneDenominator/\allowbreak ReductionToForms}, lines 174--200} and
\href{https://github.com/lsernau/abc-lean/blob/6b1a33c1a32933e35fb9584b09ac00f74f4eea16/src/New/WittVanishing/OneDenominator/ReductionToForms.lean#L531-L567}{531--567}, before the existential conclusion. Its map
$\pi$ extends \href{https://github.com/lsernau/abc-lean/blob/6b1a33c1a32933e35fb9584b09ac00f74f4eea16/src/Lib/WittJet/Order.lean#L121-L125}{\texttt{padicEval}} to the localization at $\mathfrak p$.
In the first copy, with homogenizing coordinate $T$, $\widetilde X_l=T^{c_l}Y_l$ and $w$ is the ratio
of the homogeneous coordinates for $M_*$ and $\Gamma$.
For $p\nmid t$ the point has $p$-adic coordinates
$1/t,y_l/t^{c_l}$. Slot zero reduces them modulo $p$ since the
composite $\mathbb Z_p\to W(K)\to K$ is unital and kills $p$.
\end{assumption}

\begin{lemma}\label{lem:chain}
Suppose Assumption~\ref{ass:chain} holds and $\log_2 H\ge4.4\cdot10^{74}-1$.
For each integer $1\le M\le\exp(14H)$ there exists a positive integer
$t$ prime to $M$ with $H/Q\le\log t\le2H/Q$ such that the following holds.
For any finite list of admissible systems with solutions for $t,M$,
each with at most $2D+300$ integral variables, and any $N$, there
is a prime $p>N$ with $p\nmid tM$ and a chain for each solution at
that prime satisfying
\begin{equation}\label{eq:chain-specialization}
 \pi((Y_l)_0)=y_l\bmod p,\qquad
 \pi(w_0)=M\bmod p,\qquad
 \pi((w^{-1})_0)=(M\bmod p)^{-1}.
\end{equation}
\end{lemma}

\begin{proof}
Set $e=k^{40000D}$, $z_*=k^{97D}$ and $J=H/(Qe)$.
Put $\omega=52(2D+301)$ and $\varepsilon=k^{19}$. We have
\[
  2^{12}\omega< k,\qquad 380\omega\le40000D,\qquad
  40000D+3\le416\cdot97D.
\]
Thus $\varepsilon^{20\omega}\le k^3e\le z_*^{32n}$ and
$z_*\ge 2^{21}n$. Since $D<2^{182}$, $b=211000000$,
$Q=D^{b+2}$ and $k=D^{b+10}$,
\begin{align*}
 \log_2(Qe z_*^{2^{21}n})
 &\le182\big(b+2+(b+10)D(40000+97\cdot2^{21}n)\big)\\
 &<4.388\cdot10^{74}<\log_2 H .
\end{align*}
Thus $J\ge z_*^{2^{21}n}$. The scales of part~(i) satisfy the
interpolation conditions, $k^3e\le W$ and
\[
 \log M\le14H<D^8H-1=keJ-1\le WJ\le J^2.
\]
Choose $t_0$ by part~(i) and set $\kappa=eW^4$, $t=t_0^\kappa$. This gives the
required coprimality and bounds on $\log t$ since $eJ=H/Q$.

We verify part~(ii) directly using the exact index count.
Each of the $s+1$ homogeneous blocks and the graph block has
$m+1$ variables with $n$ slots, giving $\omega_m$ indices in all
(\href{https://github.com/lsernau/abc-lean/blob/6b1a33c1a32933e35fb9584b09ac00f74f4eea16/src/New/WittVanishing/OneDenominator/SolutionAtPrime.lean#L171-L177}{\texttt{card\_wittIndex}} in \href{https://github.com/lsernau/abc-lean/blob/6b1a33c1a32933e35fb9584b09ac00f74f4eea16/src/New/WittVanishing/OneDenominator/SolutionAtPrime.lean#L171-L177}{\texttt{OneDenominator/\allowbreak SolutionAtPrime}}).
Since $n\le\omega_m\le\omega$, we have
\[
  2^{113}\omega_m n\le (2^{12}\omega_m)^{11}\le k^{11}\le\varepsilon,
  \qquad
  \varepsilon^{20\omega_m}W^4\le k^3 e W^4=k^3\kappa\le W^5.
\]
Also $\log M\le k\log t-1$ and $\Lambda=0\le J/\varepsilon$.

Now $j_*+2=6\omega_m+18\le10\omega_m$. Intersect the two
sets of stages in part~(ii) for every solution on the list with
$p>\max\{N,tM\}$. This finite intersection belongs to the same
ultrafilter. Choose a stage in it, then a witness for each solution.
The \href{https://github.com/lsernau/abc-lean/blob/6b1a33c1a32933e35fb9584b09ac00f74f4eea16/src/New/WittVanishing/OneDenominator/Rounds.lean#L281-L292}{generators} give $\mathfrak n_s\subseteq\mathfrak p$, so primality
and $\eta\notin\mathfrak p$ imply $\mathfrak v_s\subseteq\mathfrak p$.
Part~(iii) now gives
\[
 \pi((Y_l)_0)=\frac{y_l/t^{c_l}}{(1/t)^{c_l}},\qquad
 \pi(w_0)=\frac{M/t^{c_M}}{1/t^{c_M}}\qquad\text{in }K .
\]
Since $ww^{-1}=1$, this proves \eqref{eq:chain-specialization}.
The algebras, seminorms and maps $\pi$ may vary with the solution.
\end{proof}

\section{Witt vectors on the cuboid surface}\label{sec:geometry}

We construct a polynomial in the slots of three Witt vectors by
descending a section from the resolved surface. We impose normal
orders along two families of rational curves. The conics in the
second family improve the Euler characteristic, but also allow
poles on the dual symbols. To account for these poles we first
prove a weighted slope estimate.

Let $S$ be the resolution of the 48 ordinary double points of the
projective surface $\bar S$, and write $\mathcal H$ for the pullback of its
hyperplane class, also on geometric reductions. We will use
$$
  K_S=\mathcal H,\qquad \mathcal H^2=16,\qquad c_2(S)=80,\qquad
  \chi(\mathcal O_S)=8 .
$$
Indeed adjunction for a complete intersection of four quadrics gives
the canonical class, and the node resolution is crepant. The Koszul
resolution gives $\chi(\mathcal O_{\bar S})=8$, unchanged at rational
double points, and Noether's formula gives $c_2$. See
\cite[Lemma~2.1 and the ensuing computation]{StollTesta}.
We use the model obtained by blowing up the nodal locus,
discarding finitely many primes to spread out
the smooth projective resolution, the morphisms and the sign changes.
These numerical identities persist by smooth projective specialization.
The class $\mathcal H$ is nef and big.

Fix a sufficiently large prime $p$, put $K=\overline{\mathbb F}_p$
and in this section work on the geometric special fiber. The map
$$
  \varpi:S\longrightarrow\mathbb P^2,\qquad
  \varpi=[a_1^2:a_2^2:a_3^2]
$$
has degree $64$ and $\varpi^*\mathcal O(1)=2\mathcal H$. Its branch lines correspond
to the seven linear forms
$$
 \mathcal L=\{X_1,X_2,X_3,X_1+X_2,X_1+X_3,X_2+X_3,X_1+X_2+X_3\}.
$$
It is the quotient by signs away from the exceptional curves. This follows
by adjoining square roots of the seven values on the affine cone,
and then dividing out the simultaneous sign. Independence of the seven
square classes on the cone follows from valuations along their distinct
linear factors. The six triple points are given by two coordinate forms
and their sum, or by a coordinate form, the complementary pair sum and
the total sum. The three remaining intersections are double points.
These assertions follow by setting two of the forms to zero, in
characteristic different from two. Above each triple point the vanishing
three coordinates on the cuboid satisfy one nondegenerate quadratic
equation. The other coordinates are units after projective
normalization and are determined locally by their squares. Thus
there are eight nodes over each triple point. Blowing up there records
the direction of the vanishing triple on its conic.
More precisely the six triples have pairwise disjoint base schemes.
Each base ideal is the maximal ideal at each of its nodes by the
local description. The resolution is therefore the closed graph
of these six directions, since locally at most one projection needs
to be resolved. This description also spreads out after omission
of finitely many primes.

Write $\mathcal E$ for the reduced exceptional divisor. We shall
also use the strict transforms of the conics over the four lines
$X,Y,Z,T$, where $(X,Y,Z)=(X_1,X_2,X_3)$ and $T=-X-Y-Z$.
Call these lines distinguished and the three pair sums diagonals.
Permuting $X,Y,Z,T$ preserves the arrangement, up to signs, and
lifts over $K$ by permuting and rescaling square roots. On $X=0$
the seven values are $0,Y,Z,Y,Z,Y+Z,Y+Z$. Each of the three
pairs of equal squares gives an independent choice of sign, leaving
a smooth plane conic. The eight conics can meet only over triple
points. At a node over two distinguished lines, take the three
vanishing roots as local coordinates with relation $z^2=x^2+y^2$,
after rescaling. The sections $x=0$ and $y=0$ give four distinct
generators of the cone, whose strict transforms meet the exceptional
conic transversely at distinct points. This proves that the reduced
sum $\mathcal C$ of the 32 strict transforms is a disjoint union,
with $\mathcal C\mathcal E=192$. Adjunction gives
$$
 (E^2,\mathcal H E)=(-2,0),\qquad (C^2,\mathcal H C)=(-4,2)
 \qquad(E\subset\mathcal E,\ C\subset\mathcal C).
$$
The curves, their transverse intersections and adapted local
parameters lift to $W_n(K)$ for each fixed $n$ at all sufficiently
large primes, by the same model, adjoining a square root of $-1$
if necessary. We fix these lifts of the divisors throughout.
Adapted coordinates define the chosen lifts, so two local equations
for the same component differ by a unit already over $W_n(K)$.

\subsection{A weighted slope estimate}

Put $\deg_{\mathcal H} M=c_1(M)\mathcal H/16$, using the determinant for a torsion-free
sheaf. A direction is a line over the function field. We compute
its degree by saturating in codimension one, or equivalently by
taking a rational generator and using the minimum of the orders
of its coefficients in local frames. On a finite normal integral
cover $\nu:Y\to S$ we intersect the resulting Weil divisor with
$\nu^*\mathcal H$ and divide by $16\deg\nu$. This normalization is unchanged
by further finite extensions, by the projection formula.

At a component $x=0$ of $\mathcal C$ use an adapted frame $dx,dy$.
For $0\le\eta\le1$ give the normal covector extra order $\eta$,
and the dual normal vector extra order $-\eta$. Thus for
$(F^j)^*\Omega^1_S$, where $F$ denotes absolute Frobenius, the
weighted order upstairs of a vector with coefficients $a,b$ is
$$
 \min\{\operatorname{ord}(a)+e p^j\eta,\ \operatorname{ord}(b)\},
 \qquad e=\operatorname{ord}(x).
$$
For the dual change the sign of the shift. Elsewhere use ordinary
orders. The rule is intrinsic since in $d(ux)$, for a unit $u$,
the tangential coefficient is divisible by $x$, and the inverse
change has the same property. Weighted orders scale by ramification
indices, so the resulting normalized degree $\deg_\eta$ is again
invariant under extension. Principal divisors have degree zero.

\begin{lemma}\label{lem:geom-slope}
On every such cover, every direction $M$ in $\nu^*T_S$ satisfies
$$
 \deg_\eta M\le -\tfrac12-2\eta+\frac5{4p}.
$$
\end{lemma}

\begin{proof}
First we show that both $\Omega^1_S$ and
$\Omega^1_S(\log\mathcal C)$ are semistable for $\deg_{\mathcal H}$.
Write $\epsilon=0,1$ respectively. Their slopes are $1/2+2\epsilon$
since $\deg_{\mathcal H}\mathcal C=4$. A destabilizing saturated line would
be unique by wedging, as $\mathcal H$ is nef. It would thus be invariant
under signs. In a plane cotangent basis the ratio of its two
coefficients descends by Galois invariance. The saturated plane
line is $\mathcal O(-d)\subset\Omega^1_{\mathbb P^2}$ with $d\ge2$
by the Euler sequence \cite[Tag~0FMH]{Stacks}.

Call a line tangent if the plane covector annihilates its tangent
direction generically. If $n_1$ distinguished lines and $n_2$ diagonals
are tangent, the degree upstairs is at most
$$
                         -2d+(1+\epsilon)n_1+n_2.
$$
Indeed, a primitive plane covector gains no common factor unless
the branch line is tangent. In that case the normal coefficient
is a unit and the pullback of a normal differential is $2x\,dx$,
or $2x^2\,dx/x$ in the logarithmic frame. Each reduced ramification
family has degree one since its double agrees with $2\mathcal H$ up to
contracted curves. The latter have degree zero.

For $d=2$ the section of $\Omega^1(2)$ is given by a skew matrix.
All tangent lines pass through its kernel point, so $n_1+n_2\le3$
and $2n_1+n_2\le5$. For $d=3$ we have $\Omega^1(3)\simeq T_{\mathbb P^2}$.
A matrix preserving all four distinguished lines is diagonal by
the first three and scalar by the fourth, so its projective vector
field vanishes. If $n_1=3$,
permute the four lines to make $X,Y,Z$ tangent. The matrix is
diagonal, and invariance of all three diagonals would again force
a scalar. Thus $n_1+n_2\le6$ and $2n_1+n_2\le8$.
For $d=4$ the only way to have $2n_1+n_2>10$ is tangency to all
seven lines. The Euler sequence represents a section of
$T_{\mathbb P^2}(1)$ by a quadratic triple modulo radial triples.
Tangency to the axes gives $(XA,YB,ZC)$ with $A,B,C$ linear.
Then $A-B,A-C,B-C$ are multiples of $X+Y,X+Z,Y+Z$ respectively.
The latter forms are independent in odd characteristic, so
$A=B=C$, a contradiction. For $d\ge5$ even $2n_1+n_2=11$ suffices
for the bound. These estimates exclude destabilization in both cases.

On $S$ the weighted degree of a fixed cotangent direction is affine
between $\eta=0$ and $1$, because the orders are integers. Its
endpoints are the two degrees just bounded. We claim, for $j\ge1$,
that a direction $M$ in $(F^j)^*\Omega^1_S$ satisfies
$$
       p^{-j}\deg_\eta M\le\tfrac12+2\eta+\frac5{4p}.
$$
First take $h=p^j\eta$ integral. Use the bundle generated along
$\mathcal C$ by $x^{-h}(F^j)^*dx,(F^j)^*dy$, with the ordinary
pullback elsewhere. The adapted transition matrices preserve this
lattice since $h\le p^j$. Its determinant degree is $p^j+4h$.
The canonical connection on the Frobenius pullback differentiates
coefficients in pulled-back frames, so has at most logarithmic
poles in the new frame, with additional term $-h\,dx/x$ on the
first generator. If the saturated line is not horizontal,
the second fundamental form maps it nontrivially to the quotient
line tensored with $\Omega^1_S(\log\mathcal C)$, working off a
finite set. Semistability gives
$2\deg_\eta M-(p^j+4h)\le5/2$. Otherwise the generic coordinate
ratio in a pulled-back frame has zero differential and belongs to
$K(S)^p$ since $K$ is perfect. The direction descends one Frobenius
step and its degree is $p$ times the downstairs weighted degree
at the same $\eta$. The inductive estimate holds for every
downstairs weight, even when $h/p$ is nonintegral. This proves it at
integral $h$. For each direction interpolate between successive
integers of $h$, where every weighted order on $S$ is affine.
Rank-two duality subtracts $p^j+4p^j\eta$ to give the tangent bound.

Finally pass to a finite normal extension of $K(S)$ containing
all conjugates of the field of definition of a tangent direction.
If two conjugate directions are distinct, their wedge has order
at least the sum of their weighted orders. Its normalized degree
is $-1-4\eta$, and the two directions have equal degree. Otherwise
the coordinate ratio is purely inseparable and lies in
$K(S)^{1/p^j}$ for some $j$. Compare the two pullbacks on the
normalization of $S$ in the compositum of the cover field and
$K(S)^{1/p^j}$. Raising to the $p^j$th power identifies this last
field with $K(S)$ and turns the inclusion $K(S)\hookrightarrow
K(S)^{1/p^j}$ into the $j$th Frobenius. Since $(F^j)^*\mathcal H=p^j\mathcal H$
and $\deg F^j=p^{2j}$, normalization divides the preceding degree
on $S$ by $p^j$. This proves the lemma.
\end{proof}

\subsection{The energy bundle and the two normal orders}

Use Assumption~\ref{ass:witt} for the coordinate and symbol rules
of \cite[Section~12]{V}. Set
$$
 n=13,\quad P=p^{12},\quad A=400000000,\quad B=AP,\quad
 t_g=2652000,\quad\delta=t_g/A=0.00663 .
$$
Take $p>A$, so $B<p^{13}$. Let $\mathcal J_B$ be the bundle of polynomial functions of energy
at most $B$ in the positive slots of two lifted local \'etale
coordinates on the length-$n$ Witt space of $S$. The zero slots
are base functions. Slot $j$ has weight $p^j$ and energy $jp^j$.
The $j$th slot of a sum has weight $p^j$, and that of a product
has this weight separately in each factor
\cite[Corollary~1.6]{DavisKedlaya}. Its total energy is at most
$jp^j$ also for products. Indeed in characteristic $p$, writing
$V$ for Verschiebung and brackets for Teichm\"uller representatives,
$$
            V^i[x]V^h[y]=V^{i+h}[x^{p^h}y^{p^i}].
$$
One may check this in the perfection of the universal polynomial
ring. Adding the terms preserves the energy bound by homogeneity.

The lexicographic filtration starting at level 12 has symbols
$$
 E_{\underline m}=\bigotimes_{j=1}^{12}
       \operatorname{Sym}^{m_j}((F^j)^*\Omega^1_S),
 \qquad \sum_j jp^jm_j\le B .
$$
Indeed, the level-$j$ coordinate change is affine in the slots
of that level with linear part the entrywise $p^j$th power of
the Jacobian, and lower terms of energy at most $jp^j$
\cite[Lemma~12.4]{V}. Write $N=\operatorname{rank}\mathcal J_B$.
Its monomials have exponents $n_{j1}+n_{j2}=m_j$. Put
$$
 (u,v)=B^{-1}\sum_jp^j(n_{j1},n_{j2}),\qquad q=B(u+v).
$$
A bar denotes the uniform mean over these $N$ arrays. In this
section $Q$ will denote a local normal order.

In $\mathcal J_B(-t_gP\mathcal H)$ impose normal orders $\lambda B$ on
$\mathcal E$ and $\mu B$ on $\mathcal C$, where
$$
                    \lambda=0.13652,\qquad \mu=0.09386 .
$$
Both orders are integral. With first coordinate $x$ defining the
lifted divisor and prescribed order $Q$, require the coefficient
of a monomial to be divisible by $x_0^{(Q-uB)_+}$, where
$z_+=\max(z,0)$. Thus each $x_j$, including $x_0$, has normal
weight $p^j$. The condition is intrinsic, since replacing $x$
by a unit times $x$ cannot decrease normal weight by the product
rule, and the reverse change gives the converse. At a crossing
use coordinates defining both lifted divisors. The coefficient
ideal is the product of the two ideals with respective normal
weights $uB,vB$. This gives a locally free subsheaf $\mathcal K$.
The filtration restricts to it with the same coefficient ideals
on each symbol, as the conditions are monomial by monomial.

By Riemann--Roch \cite[p.~113]{BorelSerre} we have
$\chi(\mathcal K)/(NB^2)=\overline\Phi+O(B^{-1})$, where
\begin{align*}
 \Phi(u,v)={}&8(-9u^2+10uv-2\delta u+\delta^2)
     +48(\lambda-u)_+(2v-\lambda-u)\\
 &+32(\mu-u)_+(2v+2\delta-2\mu-2u)
     +192(\lambda-u)_+(\mu-v)_+ .
\end{align*}
Indeed for the unmodified symbols the splitting principle gives
$8+(L^2-L\mathcal H)/2$ per array with $L=B(u\alpha+v\beta-\delta \mathcal H)$
and formal Chern roots $\alpha,\beta$ of $\Omega^1_S$. Symmetry
and $\alpha^2+\beta^2=-144$, $\alpha\beta=80$ give the first term.

For a component $C$ of either family filter the quotient for its
single condition by normal order $l<Q$. At fixed $l$ refine by
decreasing levels, first by the total exponent at a level and then
by the exponent of $x_j$. In the transformation of $x_j$ the
linear tangential term has coefficient divisible by $x_0^{p^j}$
and lowers the latter exponent. A normal term in the tangential
slot raises the normal order and disappears. Lower-level terms
decrease the lexicographic index. The diagonal transformations
thus give conormal power $l$ (including $x_0^{l-uB}$) and
cotangent power $vB$ on $C$. We subtract
$$
 \sum_{uB\le l<Q}(1-C^2 l-2vB-t_gP\,C\mathcal H)
$$
per array, by Riemann--Roch on the rational curve. Summing gives
the two single-curve terms, with zero correction for $E$ and
an additional $B(\mu-u)_+$ for each conic before normalization.
Inclusion-exclusion adds back the length
$B^2(\lambda-u)_+(\mu-v)_+$ at each crossing.
The unmodified linear term contributes $8B(\delta-\overline u)$
on average. Thus $\chi(\mathcal K)/(NB^2)\ge\overline\Phi-8/B$.

\subsection{Dual symbols}

We refine the symbol filtration into factors
$$
 (\det\Omega^1_S)^I\otimes\bigotimes_{j=0}^{12}
    \operatorname{Sym}^{r_j}((F^j)^*\Omega^1_S),
 \qquad 0\le r_j<p,\qquad q'=q-2I=\sum_jp^jr_j ,
$$
before imposing coefficient ideals and the twist. For a two-dimensional
space $V$, multiplication of binary forms of degrees $a,b>0$ is
surjective with kernel
$\operatorname{Sym}^{a-1}V\otimes\operatorname{Sym}^{b-1}V
\otimes\det V$, by divisibility by the determinant of the two
pairs of variables. This combines factors at one level.
For $a\ge1$, $0\le b<p$, the injection by multiplication
$$
 (\operatorname{Sym}^a V)^{(1)}\otimes\operatorname{Sym}^b V
 \longrightarrow\operatorname{Sym}^{ap+b}V
$$
uses the Frobenius twist on the first factor. Its image has basis
the monomials with lowest normal digit at most $b$. For $b=p-1$
it is onto. Otherwise the quotient is
$$
 (\operatorname{Sym}^{a-1}V)^{(1)}\otimes
              (\det V)^{b+1}\otimes\operatorname{Sym}^{p-2-b}V .
$$
Indeed, multiply the first factor by lifts of the degree $p+b$ part of
$K[X,Y]/(X^p,Y^p)$, modulo the displayed image. This gives exactly the
remaining monomials. Complementary monomials pair degrees $p+b$
and $p-2-b$ perfectly into the top degree $(\det V)^{p-1}$, as
one checks on diagonal and elementary matrices. Rank-two duality
gives the formula since $p-2-b<p$. Carrying twists to
the next level terminates since $q\le B<p^{13}$. In an adapted frame
the sequences split in each normal weight. At crossings the two
weights sum to $q$. Thus each weight space is tensored throughout
with the same principal ideal, preserving exactness.
A determinant at level $j$ contributes $p^j$ to $I$, since its
Frobenius pullback is its $p^j$th tensor power. In all, the
determinants consume normal weight $I$, leaving order
$Q'=(\mu B-I)_+$ on each conic.

Let $\mathcal B$ be the dual of such a modified factor with the
Serre twist included, so the ordinary twist after removing the
determinant is $(1+t_gP-I)\mathcal H$. Write $R'$ for its rank. We claim
\begin{align*}
 h^0(\mathcal B)&\le R'(8M_+^2+9M_++3),\\
 M&=1+t_gP-I+4Q'-q'/2-2\min(Q',q')+5q'/(4p).
\end{align*}
Take $\eta=\min(1,Q'/q')$ if $q'>0$, and zero otherwise. A dual
coefficient of residual normal weight $e$ has order at least
$-(Q'-e)_+\ge -Q'+\eta e$. Its weighted order is thus at least
$-Q'$. Conditions on exceptional divisors have degree zero.

For every rank-$h$ subsheaf $\mathcal F$ of $\mathcal B$ we show
$\deg_{\mathcal H}\det\mathcal F\le hM$. In codimension one its determinant
injects into $\mathcal B^{\otimes h}$ by antisymmetrization, which
is injective even when $p\mid h!$ by the coefficient of an ordered
basis tensor. Embed dual symmetric powers in tensor powers and
$(F^j)^*T_S$ in $\operatorname{Sym}^{p^j}T_S$ by $p^j$th powers.
Using the binary multiplication filtration above, take a nonzero
graded image of a rational generator, with twists removed, in
$$
 \operatorname{Sym}^d T_S\otimes(\det T_S)^i,\qquad d+2i=hq'.
$$
The maps preserve normal weights and split locally in each weight
over the discrete valuation ring. The first nonzero graded image
therefore retains the weighted order bound. Removing the twist and
at most $hQ'$ copies of $\mathcal C$ leaves weighted degree at least
$\deg_{\mathcal H}\det\mathcal F-h(1+t_gP-I)-4hQ'$.

Over a finite splitting field the binary form splits into $d$ linear
factors. Weighted minima add. Indeed, take the largest normal exponent
attaining the minimum in each factor. At their sum only their product
attains the least order. Lemma~\ref{lem:geom-slope} bounds the degree above by
$$
 d(-1/2-2\eta+5/(4p))-i(1+4\eta)
 \le hq'(-1/2-2\eta+5/(4p)).
$$
The determinant term also covers $d=0$. This proves the claim.

Put $\mathcal B_j=\mathcal B(-j\mathcal H)$ and let
$\mathcal G_j\subseteq\mathcal B_j$ be the image of the evaluation
map of \emph{all} global sections. If its rank $h_j$ is positive,
its determinant is effective of degree at most $h_j(M-j)$.
Thus there are no sections for $j>M$. Otherwise choose $h_j$
generically independent sections and a general hyperplane curve
$C$ avoiding the nodes and the nonfree loci, on which their wedge
is not identically zero. This curve is smooth by Bertini and
connected as a complete intersection. On $C$ we have
\[
 0\longrightarrow\mathcal O_C^{h_j}
 \longrightarrow\mathcal G_j|_C\longrightarrow\mathcal T\longrightarrow0,
 \qquad \operatorname{length}\mathcal T\le16h_j(M-j).
\]
The image of restriction to $C$ has dimension at most
$h^0(C,\mathcal G_j|_C)$, so
$$
 h^0(\mathcal B(-j\mathcal H))-h^0(\mathcal B(-(j+1)\mathcal H))
 \le R'(1+16(M-j)) \qquad(0\le j\le M).
$$
Summing to $\lfloor M\rfloor$ when $M\ge0$ gives the asserted
estimate, since $1+7x-8x^2\le3$ for the fractional part $x$ of $M$.

\subsection{A single integral for the section estimate}

\begin{lemma}\label{lem:geom-section}
For all sufficiently large $p$,
$h^0(S,\mathcal J_B(-t_gP\mathcal H))>6\cdot10^{-6}NB^2$.
\end{lemma}

\begin{proof}
Put $w=q/B=u+v$. For $Q'=0$ we have $w/2\ge\mu>\delta$.
Separating the remaining cases $Q'\le q'$ and $Q'>q'$ gives
$$
 \frac{M_+}{B}\le\max(y,Z)+B^{-1}+\frac5{4p},\qquad
 y=(2\mu+\delta-2I/B-w/2)_+,\quad Z=(4\mu+\delta-5w/2)_+ .
$$
We must sum the square of this bound with the ranks of the
factors. Set
$$
 a'=2\mu+\delta+2/A,\qquad b'=4\mu+\delta,\qquad
 Y=(a'-5u/2-v/2)_+ .
$$
In a factor fix all lower normal digits $0\le n_j\le r_j$,
$j<12$, so $d_0=\sum_{j<12}p^jn_j<P$. Writing $l=r_{12}$, the
remaining weights are
$$
 u_k=(I+d_0)/B+k/A,\qquad v_k=w-u_k\ge(l-k)/A,\qquad 0\le k\le l.
$$
For $Y_k=Y(u_k,v_k)$ we have $y\le Y_0$ and
$Y_k^2-Y_{k+1}^2\le4Y_k/A$. Telescoping gives
$$
 (l+1)y^2\le\sum_{k=0}^lY_k^2+
   \sum_{k<l}(l-k)(Y_k^2-Y_{k+1}^2)
 \le\sum_{k=0}^l(Y_k^2+4v_kY_k).
$$
Here $Z$ is constant over the block. Adding over blocks recovers
the original multiplicities of $(u,v)$ by exactness in each normal
weight. The modified factors are locally free, so the dual
filtration and Serre duality \cite[Tag~0FVZ]{Stacks} bound
$h^2(\mathcal K)$ by the sum of the bounds on $h^0(\mathcal B)$. We obtain
$$
 \frac{h^0(\mathcal K)}{NB^2}
 \ge \frac{\chi(\mathcal K)-h^2(\mathcal K)}{NB^2}
 \ge\overline\Psi-\left(\frac{20}p+\frac{33}B+\frac3{B^2}\right),
 \quad \Psi=\Phi-8(Y^2+4vY+Z^2).
$$
Indeed, $\max(y,Z)+B^{-1}+5/(4p)<1$ for $p>A$.
On $[0,1]$ the derivative of $8x^2$ is at most 16, so the loss
from the dual estimate is at most $16(B^{-1}+5/(4p))+9/B+3/B^2$.

Give the $24$-simplex $\Sigma=\{z_{ji}\ge0:\sum z_{ji}\le1\}$
uniform probability measure and put $(u,v)=\sum_{j=1}^{12}(z_{j1},z_{j2})/j$. For affine forms
$L,G$ with vertex values $l_i,g_i$ we use
\begin{equation}\label{eq:geom-pair}
 650\,\mathbf E_\Sigma(L_+G)=\sum_{i=0}^{24}g_i[l_0,\ldots,l_{24},l_i]f,
 \qquad f(x)=x_+^{26}.
\end{equation}
For $0\le k\le25$ the divided difference of $f$ on $k+1$ nodes
equals the integral of $f^{(k)}$
at their barycentric combination over the standard $k$-simplex
with ordinary volume. Indeed, integrating along the edge direction
between the extreme nodes gives the divided difference recursion
by the fundamental theorem of calculus. For coincident nodes use
continuity, with value $\binom{26}k x_+^{26-k}$ if all equal $x$.
Repeating $l_i$ splits the $i$th barycentric coordinate in two.
Merging the two parts introduces that coordinate as a factor in
the integral. Now $f^{(25)}(x)=26!x_+$ and $26!/24!=650$.

Since $u,v\ge0$ and $L_+^2=L_+L$, this covers every term of
$\Psi$ except the product of two cuts. For $c_i=(-1)^i\binom{12}i$,
\[
 \mathbf E_\Sigma[(\lambda-u)_+(\mu-v)_+]
 =\sum_{i,j=0}^{12} c_i c_j\int_0^\lambda\!\int_0^\mu
           (1-ix-jy)_+^{24}\,dy\,dx .
\]
Indeed, sort each block of twelve simplex coordinates as
$s_1\ge\cdots\ge s_{12}\ge s_{13}=0$. The change $z_j=j(s_j-s_{j+1})$
preserves the sum and maps each ordered sector onto the simplex
with constant Jacobian. Thus $(u,v)$ has the law of the two block
maxima. The probability that $i,j$ specified coordinates exceed
$x,y$ in the respective blocks is $(1-ix-jy)_+^{24}$ by translation
and dilation. Inclusion-exclusion and integration give the formula.
Integrating the powers twice and evaluating \eqref{eq:geom-pair}
in rational arithmetic gives
\begin{equation}\label{eq:geom-mean}
                13955.7<10^9\mathbf E_\Sigma\Psi<13955.8 .
\end{equation}

Finally take cells with lower vertices $jp^jn_{ji}/B$ and side
lengths $jp^j/B$. Their union contains $\Sigma$ and lies in
$R\Sigma$, where $\varepsilon=1.01/A$, $R=1+24\varepsilon$.
Indeed each of $u,v$ changes by at most
$\sum_j p^j/B\le\varepsilon$ for $p>101$, and
$\sum_{j,i}jp^j/B\le24\varepsilon$. On $R\Sigma$ a Lipschitz
constant for $\Psi$ in the maximum norm on $(u,v)$ is at most
\begin{align*}
 &224R+16\delta+48(2R+4\lambda)+32(2R+2\delta+6\mu)\\
 &\hspace{12mm}{}+192(\lambda+\mu)
    +8\big(3(2a'+4R)+4a'+10b'\big)<700
\end{align*}
by differentiation on each piece. On the slice $\sum z_{ji}=s'$
with $1\le s'\le R$, we have $u+v\ge1/12$ and $4vY\le2(a')^2$.
Writing $H_i=\sum_{j=1}^{12}j^{-i}$, the slice means of $u,u^2$
are $s'H_1/24$ and $(s')^2(H_1^2+H_2)/(24\cdot25)$ respectively.
The mean of the negative part of $\Psi$ there is at most
$$
 72\frac{R^2(H_1^2+H_2)}{24\cdot25}
 +16\delta\frac{RH_1}{24}+48\lambda^2+64\mu^2
 +8\big(3(a')^2+(b'-5/24)^2\big)<4 .
$$
The cells have equal volume. Subtracting the loss on the shell
and the variation within the cells, we obtain
$$
 \overline\Psi\ge
 \frac{\mathbf E_\Sigma\Psi-4(R^{24}-1)}{R^{24}}-700\varepsilon
 >6370\cdot10^{-9}
$$
by \eqref{eq:geom-mean}. The remaining loss for $p>A$ is less
than $51\cdot10^{-9}$. Since $\mathcal K$ is a subsheaf of
$\mathcal J_B(-t_gP\mathcal H)$, this proves the lemma.
\end{proof}

\subsection{Descent to three Witt variables}\label{sec:down}

The transfer theorem for rational varieties in \cite[Section 12.1]{V}
does not apply directly to $S$. We descend a section to the plane
and keep track of the multiplicities at the six triple points.
We evaluate linear forms by Witt ring operations.
Writing $U=G^2Y$ below means an identity of Witt vectors, while
divisibility by $G_0$ is in the ordinary polynomial ring in the slots.

\begin{proposition}\label{prop:section}
For every sufficiently large prime $p$, put
$$
 \begin{gathered}
 n=13,\quad P=p^{12},\quad A=400000000,\quad t_g=2652000,\\
 r=2A=800000000,\qquad a=7r-t_g=5597348000.
 \end{gathered}
$$
There is a nonzero scalar polynomial $f$ in the slots
of three length-$n$ Witt vectors $X_1,X_2,X_3$ over $K$, homogeneous
of weight $aP$ and of energy at most $rP$. It satisfies
$f(vX)=v_0^{aP}f(X)$ for every Witt unit $v$ and has the
following divisibilities in every integral unimodular frame.
\begin{enumerate}
\item For first coordinate $U\in\mathcal L$, substituting $U=G^2Y$
makes $f$ divisible by $G_0^{2rP}$.
\item For first coordinates $U,V$ from a distinguished triple,
substituting $U=G^2Y,\ V=G^2Z$ makes $f$ divisible by $G_0^{6rP}$.
\end{enumerate}
The remaining coordinates and the Witt vectors on the right are independent.
\end{proposition}

\begin{proof}
In the affine space of the $3n$ slots, work on the open set where
each $L(X)_0=L(X^{(0)})$, $L\in\mathcal L$, is a unit. Adjoin the
seven Witt square roots $y_L$ of $L(X)$. The resulting cover is
finite \'etale with independent sign changes. Indeed one adjoins
the seven base roots, then each higher slot is determined uniquely
by the preceding slots since $2y_{L,0}^{p^j}$ is a unit.
The cover is integral by independence of the square classes.
The projective tuple $[y_L]$ gives a Witt point of the smooth open
part of $S$. The induced map to the Witt space of $S$ is dominant,
since a projective Witt point in this open set can be normalized by
a unit coordinate and its three squared edge coordinates give $X$.

The seven sign changes lift to the resolution and its smooth model.
They preserve the energy filtration and act on the tautological
line. Hence they act on the nonzero section space in
Lemma~\ref{lem:geom-section}. As commuting involutions in odd
characteristic they admit a common nonzero eigenvector $\sigma$.
Using $-\mathcal H$ as the pulled-back tautological line, write
$$
  \sigma([y_L])=F(y)\,\big((y_{L,0})_{L\in\mathcal L}\big)^{\otimes t_gP}.
$$
By dominance $F$ is a nonzero regular function on the cover.
Scaling the tuple by a Witt unit $u$ multiplies $F$ by $u_0^{-t_gP}$.
By equivariance of the tautological frame, each sign change acts on
$F$ by its eigenvalue $\pm1$ on $\sigma$. Thus $F^2$ descends to a nonzero
regular function $R(X)$ after inverting $M(X^{(0)})$. Each Witt unit
$v$ over $K$ has a square root $u$ by the same recursion. Hence
$$
 R(vX)=v_0^{-t_gP}R(X).
$$
Since $([\xi]X_i)_j=\xi^{p^j}X_{i,j}$ for a Teichm\"uller unit
$[\xi]$ \cite[Proposition~4.7]{Rabinoff}, $R$ has weight $-t_gP$.

To bound the poles of $R$, extend the valuation of $L(X^{(0)})=0$
to the cover with $\operatorname{ord}(L(X^{(0)}))=1$. The other six
roots and their inverses have integral slots. For $z=y_L$ we claim
\begin{equation}\label{eq:slot-pole}
 \operatorname{ord}(z_j)\ge(1/2-j)p^j\qquad (0\le j<n).
\end{equation}
This holds at $j=0$. In the $j$th slot of $z^2$ the term containing
$z_j$ is $2z_0^{p^j}z_j$ for $j>0$. Each other monomial has weight
$2p^j$ and energy at most $jp^j$ by the Witt multiplication rule
of \cite[Section 2.3]{W}. Its valuation by induction is at least
$(1-j)p^j$. The $j$th slot of $L(X)$ is integral, so division by
$2z_0^{p^j}$ proves \eqref{eq:slot-pole}.

Normalize the projective tuple by any of the other six roots.
Its base then reduces to a smooth point over the generic point of
the branch line. At such a point a pair of the affine ambient
coordinates gives \'etale coordinates, by a nonzero Jacobian minor
of the four equations. In the normalized tuple, every positive
slot $j$ has valuation at least $-jp^j$ by \eqref{eq:slot-pole}
and the energy rule for multiplication by an integral unit.
Regular base functions have nonnegative valuation. The energy of
$\sigma$ and the unit change of frame thus give
$\operatorname{ord}(F)\ge-AP$ and $\operatorname{ord}(R)\ge-2AP$.
The polynomial ring in the slots is factorial, so
\begin{equation}\label{eq:clear}
   f(X)=R(X)\prod_{L\in\mathcal L}L(X^{(0)})^{rP}
\end{equation}
is a nonzero polynomial. Its asserted weight follows from that of $R$.
The transformation law for $R$ gives that for $f$ on the open
set and hence everywhere by density.

For the energy bound, work over the field of the base slots
extended by their seven square roots $y_{L,0}$.
Solving recursively for $y_{L,j}$ expresses it as a polynomial of
energy at most $jp^j$ in the positive slots of $X$. Indeed the
coefficient $2y_{L,0}^{p^j}$ of the unknown belongs to the base
field extension, and the remaining terms obey the energy bound
by the same multiplication rule as in \eqref{eq:slot-pole}.
The recursion for the inverse of a Witt unit has the same property,
with coefficient $y_{L,0}^{p^j}$. Hence normalizing the projective
tuple preserves the energy bound. Taking two affine ambient
coordinates as local \'etale coordinates, we obtain energy at most
$AP$ for $F$, and at most $rP$ for $F^2$. The positive slots of
$X$ are algebraically independent over the extended base field.
Descent and multiplication by the base factors in \eqref{eq:clear}
therefore preserve this bound.

We must also check regularity after each substitution. Retaining
$G$ as a variable makes the substitution invertible over $G_0\ne0$
by division by $G^2$, so the rational identity for $R$ pulls back
on a dense open set. In both substitutions work in the discrete
valuation ring at $(G_0)$ in the new slot space. Adjoin the required
square roots of the base units and localize the finite \'etale algebra at a prime
over $(G_0)$. The uniformizer remains $G_0$, and the roots lift uniquely.
For $U=G^2Y$ the other six forms and $Y$ have unit bases. Take
$G\sqrt Y$ as the remaining root. All slots are integral, and the point reduces
to a smooth point on the branch divisor. Hence $R$ is regular at
this valuation. The product in \eqref{eq:clear} contributes $G_0^{2rP}$.

In the second substitution the third form of the triple is
$\pm U\pm V$ with the appropriate signs. The vanishing roots may
thus be taken as
$$
  G\sqrt Y,\qquad G\sqrt Z,\qquad G\sqrt{\pm Y\pm Z}.
$$
All three radicands inside the square roots have unit bases at the
chosen generic point, as do the other four forms. The projective
tuple is now supplemented by the direction
$[\sqrt Y:\sqrt Z:\sqrt{\pm Y\pm Z}]$ for the triple.
Each of the other five triples contains a unit, so its direction
is defined as well. This gives a Witt point of the blowup over the
extended valuation ring. Indeed, the displayed direction lies on
the required conic and agrees with the graph over the fraction
field, where $G$ is a Witt unit. The inclusion into the fraction
field induces an injection of Witt rings slot by slot. In the charts
given by unit coordinates the closed graph equations therefore
hold over the ring as well.
This verifies regularity on the resolution even when the base
reduces to a node. Trivializing by one of the four unit coordinates
again makes $R$ integral. The three factors in
\eqref{eq:clear} contribute $G_0^{6rP}$. A valuation inequality at
the generic point of the coordinate hyperplane of the new slot
space is precisely the required polynomial divisibility.
\end{proof}

\section{Eliminating the higher components}\label{sec:elimination}

Truncation by energy and differentiation by weight give the
factor $(12!)^{-2}$ below. Put
\begin{equation}\label{eq:elim-parameters}
 r=800000000,\quad t_g=2652000,\quad
 a=7r-t_g,\quad a_0=a-r,\quad \theta=1325830 .
\end{equation}
In this section write the slots of two length-$13$ Witt vectors as $X=(Z,W)$,
with $Z$ the base pair and $W$ the 24 higher slots. Let $|I|,E(I)$
be the weight and energy of a slot monomial of exponent $I$.
For $G\in K[Z,W]$ let $E(G)$ be its maximum monomial energy and
put $\partial^{[I]}G=[Y^I]G(X+Y)$ using Witt addition.
For a nonarchimedean valued extension of $K$ with absolute value
$\nu$ trivial on $K$, a center $x'$ and real numbers
$\sigma,\delta\ge0$ with $\log\nu(x'_{i,j})\le p^j\sigma$, set
\[
 \mathcal N(G)=\max_I
 \big\{\log\nu((\partial^{[I]}G)(x'))-|I|\delta\big\}.
\]
This is the logarithm of the Gauss norm on the increments. It is
additive on products, and $\mathcal N(G)\le\gamma\sigma$ for $G$
of weight at most $\gamma$. Also
\begin{equation}\label{eq:cauchy}
 \mathcal N(\partial^{[I]}G)\le\mathcal N(G)+|I|\delta .
\end{equation}
Indeed, replace one increment by the Witt sum of two increments
with the same radii, and take a coefficient in the second.
Weighted homogeneity makes the substitution norm nonincreasing.

\begin{proposition}\label{prop:elim}
Let $p$ be sufficiently large and $F$ a nonzero polynomial
over $K$ of weight at most $\gamma=a_0P$ and energy at most $rP$.
Under Assumption~\ref{ass:witt} there exists a nonzero
$B_*(Z)\in K[Z]$ of degree less than $D$ such that, simultaneously
for all the above data,
\[
 \mathcal N(F)\le\gamma\sigma-\theta P\delta
 \quad\Longrightarrow\quad
 \mathcal N(B_*)\le D\sigma-\delta/200 .
\]
\end{proposition}

\begin{proof}
\emph{Preliminary elimination.} Let $\mathcal G$ consist of the nonzero
$\partial^{[I]}F$ with $|I|<P$. Their common zeros are the points
of index at least $P$. By Assumption~\ref{ass:witt} with $A=a_0$
some $0\ne C(Z)$ vanishes on their base pairs. The Nullstellensatz
over $K$ gives, for some $m\ge1$,
\begin{equation}\label{eq:elim-prelim}
 0\ne C(Z)^m=\sum_{G\in\mathcal G} H_G(X)G(X).
\end{equation}
Fix this identity, with no bound on $m$ or the multipliers. For
all discs in the hypothesis put
\[
 R=rP,\quad \Theta=(\theta-1)P,\quad \lambda=\Theta/R,\quad
 L=R+\max_{G\in\mathcal G} E(H_G),
\]
omitting zero multipliers in the maximum. Addition preserves both
filtrations, since the $j$-th component is homogeneous of weight
$p^j$ and uses only levels $\le j$. Thus every $G$ has weight
at most $\gamma$, energy at most $R$ and, by \eqref{eq:cauchy},
$\mathcal N(G)\le\gamma\sigma-\Theta\delta$.

\emph{A square matrix over the base.}
For an integer $d>L$, set the two base slots of $Y$ to zero only
when forming the rows below. The norm $\mathcal N$ still uses all 26 slots.
Here $\alpha,\beta$ index the 24 higher slots, with zero base
exponents understood. Take the $M_d$ columns indexed by $Y^\beta$
with $E(\beta)\le d$. The available rows are
\[
 \big([Y^\beta]\,Y^\alpha u(X+Y)\big)_\beta,\qquad
 u=G_1\cdots G_j,\quad G_i\in\mathcal G,\quad jR+E(\alpha)\le d .
\]
The empty products include the identity matrix. In decreasing
order of $j$, breaking ties by increasing $|\alpha|$ and then
arbitrarily, select a basis greedily over $K(X)$. Write $A_d$ for
its nonzero determinant.

Every selected row satisfies $jR+E(\alpha)>d-L$. Otherwise
multiply that row by $C(Z)^m$ and use \eqref{eq:elim-prelim}
at $X+Y$. The base is unchanged. Expanding $H_G(X+Y)$ gives a sum
of rows with product $uG$ and shift $\alpha+\epsilon$,
$E(\epsilon)\le L-R$. All these rows are admissible and earlier,
contradicting the choice of the row.

In fact $A_d\in K[Z]$. Replace each $Y^\alpha$ by $(X+Y)^\alpha$.
Setting $X=0$ recovers $Y^\alpha$. Every other term contains an
$X$-slot of positive weight and hence has smaller $Y$-weight.
Witt addition does not increase energy. The correction is thus a
combination of earlier rows, hence of earlier selected rows.
The determinant is unchanged. The new rows are
translations of the polynomials $W^\alpha u(X)$, of energy
at most $d$. Their coefficient matrix in the $W$-monomials over
$K[Z]$ is multiplied on the right by a unitriangular translation
matrix, as seen by ordering the monomials by weight. This proves
the claim.

\emph{Degree and order.}
An entry in column $\beta$ is zero unless $\alpha\le\beta$
componentwise. Otherwise it is $\partial^{[\beta-\alpha]}u$ in the
higher directions, of weight at most $j\gamma$. Combining the bound
$j\gamma\sigma$ with \eqref{eq:cauchy} bounds its logarithmic norm by
\[
 j\gamma\sigma-(j\Theta+|\alpha|-|\beta|)_+\delta,
 \qquad y_+=\max(y,0).
\]
Since $12\lambda<1$, the row inequality gives
$j\Theta+|\alpha|\ge\lambda(d-L)$. Expanding by permutations,
\begin{align*}
 \deg A_d&\le w_d=M_d d\gamma/R,\\
 \mathcal N(A_d)&\le w_d\sigma-\eta_d\delta,\qquad
 \eta_d=\sum_{E(\beta)\le d}\big(\lambda(d-L)-|\beta|\big)_+ .
\end{align*}
Terms with positive summand already satisfy
$E(\beta)\le12|\beta|<d$. With $U_*=\prod_{j=1}^{12}p^{2j}$,
the two simplex integrals obtained as $d\to\infty$ give
\[
 \frac{M_d}{d^{24}}\longrightarrow
 \frac1{24!\,U_*(12!)^2},\qquad
 \frac{\eta_d}{d^{25}}\longrightarrow
 \frac{\lambda^{25}}{25!\,U_*}.
\]
The coefficients defining the first simplex are $jp^j$, each
twice. The second uses $p^j$, each twice, with one additional
coordinate of weight one for the positive part. Here $p,F,L$
are fixed. In particular
\[
 \frac{201}{100}\lim_{d\to\infty}\frac{w_d}{\eta_d}
 =\frac{201\cdot25a_0r^{24}}{100(\theta-1)^{25}(12!)^2}
 <430\cdot10^{52}<D .
\]
Fix a single $d$ with $\eta=\eta_d>0$ and $201w_d<100D\eta$.

\emph{Extraction of a root.}
Choose a power $q'>200\eta$ of $p$ and set $i=\lfloor201q'/(100\eta)\rfloor$,
so $2.005q'<i\eta\le2.01q'$. By perfection of $K$, now indexing
only the base slots by $I=(I_1,I_2)$, write
\[
 A_d^i=\sum_{0\le I_1,I_2<q'}Z^I B_I(Z)^{q'} .
\]
Choose a nonzero term with maximal $I_1+I_2$. Its Hasse derivative
of index $I$ in the two base variables, applied to the entire sum,
is $B_I^{q'}$. Indeed, positive exponents from a $q'$-th power
are at least $q'$, and no other nonzero residue covers $I$
componentwise. Base addition is ordinary addition. Consequently
$B_*=B_I$ has degree at most $iw_d/q'<D$, and
\[
 \mathcal N(B_*)\le
 \frac{iw_d\sigma-(i\eta-I_1-I_2)\delta}{q'}
 \le D\sigma-\delta/200 .
\]
The choice depended on $F$ and $p$ alone.
\end{proof}

The proof applies at any prime admitting \eqref{eq:elim-prelim}
and the stated Witt rules. For an explicit threshold for the
identity, one can also use \cite{Sernau},
\href{https://github.com/lsernau/abc-lean/blob/6b1a33c1a32933e35fb9584b09ac00f74f4eea16/src/New/WittVanishing/JetElimination/Main.lean#L206-L275}{\texttt{JetElimination/Main.lean}, lines 206--275}.
The lower set consisting of $Z$ and slot one of the first vector
omits 23 slots. For $N=24a_0$ the order is $24\gamma/N=P$.
The ratio of weight to order is at most $(N+2)^{25}$, so for
$p>(N+2)^{25}$ the ideal membership lemma eliminates the last higher slot.

\section{The systems and the two rounds}\label{sec:arithmetic}

\subsection{Groups of prime divisors}

For $x=(a_1^2,a_2^2,a_3^2)$ all seven $L(x)$, $L\in\mathcal L$,
are squares. At any prime $\ell$,
primitivity gives $x\not\equiv0\bmod \ell$. At most three forms vanish
there, and every vanishing triple is distinguished. Indeed, if some
coordinate vanishes, only the sum of the remaining two and the
total can also vanish when both remaining coordinates are units.
If two vanish, only their sum also vanishes. For three units the total
and a pair sum cannot both vanish, and all three pair sums could
vanish only for $\ell=2$ with all edges odd, impossible modulo four.
In a triple the minimum order occurs at least twice by ultrametricity.

Group primes dividing $M(x)$ by their vanishing forms and, for triples,
by a form of largest order, breaking ties consistently. In each nonempty
group $\mu$ retain the vanishing forms $M_{\mu i}$, except that in a
triple we retain the selected form first and one fixed other form
second. The table gives their divisors $\mathcal W_{\mu i}$ and the local
factors of $G=g_{\mu1},J=g_{\mu2}$, omitting $J$ for a single form.
$$
\begin{array}{c|c|c|c}
\text{orders at }\ell & \text{local factors in }(G,J)&
 (k_{\mu1},k_{\mu2}) & (\mathcal W_{\mu1},\mathcal W_{\mu2})\\ \hline
 2v & (\ell^v,-)&(1,-)&(G^2,-)\\
 2v,2w & (\ell^v,\ell^w)&(1,1)&(G^2,J^2)\\
 2(v+w),2v,2v &(\ell^v,\ell^w)&(3,1)&(G^2J^2,G^2)
\end{array}
$$
Multiply local factors over the group, allowing $w=0$ in the last row.
There are at most $7+21+18=46$ groups and at most $92$ entries.
Distinct groups have disjoint prime supports, though $G,J$ in a
triple group need not be coprime.

Use integral variables $G_{\mu j}$ with values $g_{\mu j}$ and write
$\mathcal W_{\mu i}$ for the indicated monomials in these variables.
With the parameters of \eqref{eq:constants} and \eqref{eq:elim-parameters} put
\[
 d_\mu=\prod_j G_{\mu j}^{2r k_{\mu j}},\qquad
 d=\prod_\mu d_\mu,\qquad E=\prod_{\mu,j}G_{\mu j}^{14}.
\]
The table gives $\prod_{\mu,j}g_{\mu j}^{k_{\mu j}}
=\prod_{L\in\mathcal L}\sqrt{L(x)}$. Thus, writing $\mathrm{int}$ for integer values,
\begin{equation}\label{eq:dsize}
 d_{\rm int}=M(x)^r,\quad
 2rH\le\log d_{\rm int}\le14rH,\qquad
 \log E_{\rm int}\le98H,\quad \deg d\le92\cdot6r<10^{12}.
\end{equation}
The integer values of the complementary products $d/d_\mu$
(omitting group $\mu$) have gcd one. Successive B\'ezout identities
give integers $\zeta_\mu$ with
\[
  \sum_\mu \zeta_\mu(d/d_\mu)_{\rm int}=1,\qquad
  |\zeta_\mu|\le(2d_{\rm int})^{46}.
\]

\subsection{One division per row}\label{sec:system}

Choose $t$ by Lemma~\ref{lem:chain} with $M=M(x)$ before forming any
systems and set $\tau=\log t$.
For each selected row put $L=L_j$, $q=L(x)$ and divide
\[
           t^k=\lambda d_{\rm int} q+R,\qquad
           0\le R<d_{\rm int}q.
\]
Use $U,\Gamma,M_*,w$ as in Section~\ref{sec:chain-interface},
with $w$ invertible of value $M(x)$. Give $X_i$ the value $x_i$
and $U',V_i,W_i$ the values $u,v_i,\widetilde w_i$ from \eqref{eq:lifts}.
Give $Y_{\mu i}$ the integral quotients
$M_{\mu i}(x)/(\mathcal W_{\mu i})_{\rm int}$. Other variables bear
the names of their values. These choices satisfy the relations
\begin{equation}\label{eq:system}
 \begin{aligned}
 &w-M_*,\qquad M_*-M(X),\qquad
             \sum_\mu \zeta_\mu (d/d_\mu)-1,\\
 &M_{\mu i}(X)-\mathcal W_{\mu i}Y_{\mu i}\quad\text{for each retained form},
     \qquad U^k-\lambda d L(X)-R,\\
 &V_i-U'X_2^i X_3^{D-i}-L(X)W_i\qquad(0\le i\le D).
 \end{aligned}
\end{equation}
For $h_q=\lceil \log_t(q)\rceil$ assign the integral variables these exponents
\[
\begin{array}{c|c@{\qquad}c|c}
 \text{variable}&\text{exponent}&\text{variable}&\text{exponent}\\ \hline
 U&1&\Gamma,M_*&c_M=\lceil \log_t(M(x))\rceil\\
 X_i&\lceil \log_t(x_i)\rceil&G_{\mu j}&\max(1,\lceil \log_t(g_{\mu j})\rceil)\\
 Y_{\mu i},\zeta_\mu,R&10^{12}Q&\lambda&\lceil k-\log_t(d_{\rm int}q)\rceil\\
 U',V_i&h_q,\ h_q-D&W_i&3DQ
\end{array}
\]
Every edge exceeds one since positive squares cannot differ by one.
From $c^2/3\le q\le(3D+1)c^2$ we have $Q/2\le \log_t(q)\le3Q$.
For $V_i$ use \eqref{eq:rows} and $2\rho/\tau\ge D^2$. The values
of $Y_{\mu i}$ lie in $[1,c^2]$. For $W_i,R,\zeta_\mu$ use \eqref{eq:lifts},
\eqref{eq:dsize} and $46(14r+1)<10^{12}$. Since
$rQ\le \log_t(d_{\rm int}q)\le(14r+3)Q$ and $c_M\le14Q+1$,
the exponent of $\lambda$ lies in $[1,k-2c_M]$. All others are
at most $3DQ$. Thus the weights and sizes are admissible.

There are at most $6+92+92+46+3+2(D+1)<2D+300$ integral variables
and fewer relations. Their degrees are at most $k$ and their
coefficient norms at most $\max(47,3D+3)<2^k$, since $\|M(X)\|_1=24$.
For the same $t$, Lemma~\ref{lem:chain} now supplies chains for this
finite list at one prime $p>|\Delta_0|$ large enough for
Propositions~\ref{prop:section} and~\ref{prop:elim}. Work in any
one of these chains.

\subsection{Shifts preserving the seven forms}\label{sec:shift}

Fix a single $f$ from Proposition~\ref{prop:section} for this $p$.
For a monomial of $f$ let $d_i$ be its weight in $X_i$ divided by $P$. Then
\begin{equation}\label{eq:orders}
        d_i\ge r,\qquad d_i+d_j\ge3r\quad(i\ne j),\qquad
        \sum_i d_i=a.
\end{equation}
Indeed under $X_i=G^2Y$ the part of weight $d_iP$ has weight
$2d_iP$ in $G$ and survives, as setting $G=1$ shows. Applying the
contact divisibilities to one coordinate or to $X_i,X_j$ together
gives the bounds. It follows that
\begin{equation}\label{eq:margin}
       \log d_{\rm int}-\sum_i d_i\log x_i\ge2t_g\log a_3 .
\end{equation}
Temporarily order $a_1\le a_2$. By summation by parts,
$\sum_i d_i\log x_i\le2(r\log a_1+2r\log a_2+(4r-t_g)\log a_3)$.
Since $b_1b_2b_3c\ge a_2a_3^3$, this proves \eqref{eq:margin}
in either ordering.

Put
\[
 \mathcal R(X)=
 \begin{pmatrix}
 -X_1(X_1+X_3)(X_1+X_2)&X_1(X_1+X_3)(X_1+2X_2+X_3)\\
 X_2(X_2+X_3)(X_1+X_2)&X_2(X_2+X_3)(X_1+X_3)
 \end{pmatrix}.
\]
For a column $\Xi$ of two Witt increments put
$X^\sharp=X+\binom{\mathcal R(X)\Xi}{0}$. Then
\[
 X_3\det\mathcal R=-2M(X),\qquad
 L'(X^\sharp)=L'(X)(1+H_{L'1}\Xi_1+H_{L'2}\Xi_2)
 \quad(L'\in\mathcal L)
\]
with integral quadratic forms $H_{L'i}$, possibly zero. Indeed the
column sums are $(X_2-X_1)(X_1+X_2)(X_1+X_2+X_3)$ and
$(X_1+X_3)(X_1+X_2)(X_1+X_2+X_3)$.
These ring identities preserve every specified factor of $L'(X)$.

Set $f_I^\sharp=[\Xi^I]f(X^\sharp)$, with $|I|$ the weight of $\Xi^I$. For $|I|<\theta P$ a monomial
of weights $d_iP$ contributes only terms of weights $(d_i+e_i)P$ with
$e_i\in P^{-1}\mathbb Z_{\ge0}$ and $\sum e_i=2|I|/P$. Indeed each $X_i$ acquires a factor
with constant term one and remaining terms quadratic in $X$ and
linear in $\Xi$. Slot $j$ has weight $p^j$ separately in each
factor of a Witt product and in total for a sum. Thus
\eqref{eq:dsize} and \eqref{eq:margin} give
\begin{equation}\label{eq:margin-shift}
 \begin{aligned}
 \log d_{\rm int}-\log E_{\rm int}-\sum_i(d_i+e_i)\log x_i
 &\ge\big(2t_g(1-10^{-4})-4\theta-98\big)H\\
 &=51.6H>11H .
 \end{aligned}
\end{equation}
Here $\log a_3\ge H-\frac12\log3$.

\subsection{The contact polynomials}

For a Witt expression $Y$ the map $Y\mapsto Y^\flat=Y_0^P$ is
additive and multiplicative. At $(\nu,h)$ and for any real $\varepsilon$ write $A\simeq_{\varepsilon} A'$
for scalar polynomials if $\log\nu(A-A')\le(\varepsilon-k)Ph$.

\begin{lemma}\label{lem:contact-tests}
For each $I$ as above there is a scalar polynomial $Z_I$ of
weight at most $10^{13}P$ in the slots of $X_i,G_{\mu j},Y_{\mu i},\zeta_\mu$,
independent of the row and its division, such that on all three sets $\mathcal T_i$
\[
 (d/E)^\flat Z_I\simeq_{10^{13}} f_I^\sharp,\qquad
 d^\flat Z_I\simeq_{10^{13}} E^\flat f_I^\sharp .
\]
All monomial quotients are formed by subtracting exponents.
\end{lemma}

\begin{proof}
Complete the retained forms of group $\mu$ to an integral unimodular
frame, using that two distinct nonzero $0,1$-rows here have a
$2\times2$ minor $\pm1$. In this frame substitute
\[
 M_{\mu i}(X)=\mathcal W_{\mu i}Y_{\mu i}+\Delta_{\mu i}
\]
with independent Witt errors. Temporarily scale each error by
$\prod_j [G_{\mu j,0}]^{14}$, where brackets denote Teichm\"uller
representatives. For any length-13 Witt vector $G$ over a ring of
characteristic $p$, the vector $N=G-[G_0]$ has $N^{13}=0$.
Hence $[G_0]^{14}=(G-N)^{14}$ is a multiple of $G^2$.
All the scaled errors are therefore divisible by the designated
$\mathcal W_{\mu i}$, and the same divisibilities hold after the shift.

In the single and pair cases apply the first contact in
Proposition~\ref{prop:section} separately for each factor. In the
triple case use the second contact for the common factor and the
first for the additional factor. The bases $G_{\mu j,0}$ are
independent variables in the polynomial calculation, so these
divisibilities multiply to give $d_\mu^\flat$.
They persist under extraction of $[\Xi^I]$. Scaling a Witt vector
by $[G_0]^{14}$ multiplies slot $l$ by $G_0^{14p^l}$.
Thus in every monomial of total error weight at most $P$,
undoing the scaling costs at most $14P$ powers of each base.
With $E_\mu=\prod_j G_{\mu j}^{14}$ we have
\[
 f_I^\sharp=(d_\mu/E_\mu)^\flat A_{\mu I}+\mathcal E_{\mu I},
\]
after restoring the actual errors from \eqref{eq:system}. Each remainder
monomial has error weight $e>P$ before restoration. Its error factors
thus contribute at most $-ekh$ to the logarithmic norm after restoration.
Assigning temporary weight $5p^j$ to error slots of level $j$ bounds
the substituted slots at that level by the same weight. The differences
in \eqref{eq:system} respect this bound. Hence the total weight is at most
$5(a+2\theta)P$ and $\log\nu(\mathcal E_{\mu I})\le(5(a+2\theta)-k)Ph$.

Now take
\[
 Z_I=\sum_\mu \left(\zeta_\mu\prod_{\mu'\ne\mu} E_{\mu'}\right)^\flat
                    A_{\mu I}.
\]
Multiplication by $(d/E)^\flat$ gives coefficient
$(\sum_\mu \zeta_\mu d/d_\mu)^\flat$ on $f_I^\sharp$, which is within
logarithmic error $-kPh$ of one. Multiplying once more by
$E^\flat$ gives the second formula. All stated weight and error
bounds follow from $5(a+2\theta)+3\cdot92\cdot6r+1<10^{13}$.
\end{proof}

\subsection{The first vanishing test}

We apply \eqref{eq:chain-test} with $i=0$ to each $Z_I$.
For the tests below we use the division in \eqref{eq:system} in the form
\begin{equation}\label{eq:division}
 U_0^{kP}Z\simeq_D(\lambda d L(X))^\flat Z+R^\flat Z
\end{equation}
for tests of weight at most $DP$ involving only integral variables
other than $\lambda$. Under the premise of \eqref{eq:chain-test},
\[
 P^{-1}\log\nu(R^\flat Z)\le(D+1)((3DQ+13)\alpha+\xi)
                   \le(k-1)\alpha+k\xi .
\]
Errors with subscript at most $2D$ have nonpositive logarithmic norm.

For $Z=Z_I$ the first term reduces by Lemma~\ref{lem:contact-tests}
to $\lambda^\flat L(X)^\flat E^\flat f_I^\sharp$ with subscript
at most $10^{13}+2$. Since $x_1,x_3\le q$, both exponents in $L$
are at most $h_q$, offsetting the quotient deduction $\log_t(q)$.
With $C=2+92\cdot14+a+2\theta$, \eqref{eq:margin-shift} gives
the following upper bound on the logarithmic norm divided by $P$
\[
 (k-11H/\tau+14C)\alpha+C\xi\le(k-1)\alpha+k\xi .
\]
Indeed each ceiling and the allowance in \eqref{eq:chain-test}
cost at most $14$ per unit of weight, and $H/\tau\ge Q/2$.
It follows from \eqref{eq:chain-out} and the first formula of
Lemma~\ref{lem:contact-tests} that on $\mathcal T_1$
\begin{equation}\label{eq:sharp-small}
 \log\nu(Z_I)\le-kPh,\qquad
 \log\nu(f_I^\sharp)\le-kPh/2\qquad (|I|<\theta P).
\end{equation}

\subsection{One equation for all the rows}

\begin{lemma}\label{lem:one-B}
There is a single nonzero homogeneous $B\in K[X_1,X_2,X_3]$ of
degree $D$ such that in every chain
\[
             \log\nu(B(X^{(0)}))\le-kh/10^9
                        \qquad ((\nu,h)\in \mathcal T_1),
\]
where $X^{(0)}$ is the triple of base components.
\end{lemma}

\begin{proof}
Put $F(X_1,X_2)=f(X_1,X_2,1)$ for Witt indeterminates $X_1,X_2$.
On the dense open set where $X_3$ is a unit, equivariance
recovers $f$ from $F$. Thus $F\ne0$.
Its weight is at most $(a-r)P$ by \eqref{eq:orders}, and its
energy at most $rP$.

Fix $(\nu,h)\in\mathcal T_1$ with $h>0$. Write $\mathcal O$ for
the valuation ring of $K_\nu=\operatorname{Frac}(S_{\rm ch}/\ker\nu)$.
By \eqref{eq:system}, $|M(X)w^{-1}-1|_\nu\le-(k-1)h$.
Thus $M(X)w^{-1}\in W_{13}(\mathcal O)$ has unit base and is
invertible there, since the kernel of projection to the base is
nilpotent. Multiplying its inverse by $w^{-1}$ gives
$|M(X)^{-1}|_\nu\le h$.
Factoring $M(X)$ and using $X_3\det\mathcal R=-2M(X)$ gives
\[
 |X_3^{-1}|_\nu\le7h,\qquad
 |(\det\mathcal R)^{-1}|_\nu\le2h,\qquad
 |(\mathcal R^{-1}X_3)_{ij}|_\nu\le6h .
\]
Take $x'=(X_1/X_3,X_2/X_3)$, $\sigma=8h$ and
$\delta=kh/(3\cdot10^6)$. Equivariance gives a polynomial identity
in increments $Y$,
\[
 F(x'+Y)=X_{3,0}^{-aP}\sum_I f_I^\sharp(X)
                        (\mathcal R^{-1}X_3Y)^I .
\]
The monomials use the slots of the two indicated Witt vectors.
Weight $j$ in $Y$ comes only from $|I|=j$, with weight $j$ in
the matrix entries too. For $j<\theta P$, \eqref{eq:sharp-small}
bounds the logarithmic coefficient norm by
\[
       (-k/2+7a+6\theta)Ph\le-\theta P\delta ,
\]
since $7a+6\theta<k(1/2-\theta/(3\cdot10^6))$.
Higher weights have coefficient bound $a_0P\sigma$ by homogeneity
of Witt addition. Therefore
$\mathcal N(F)\le a_0P\sigma-\theta P\delta$.

Apply Proposition~\ref{prop:elim} to this $F$ and homogenize $B_*$
to degree $D$ in $X_3$. The Gauss norm bounds evaluation at the center, so
\[
 \log\nu(B(X^{(0)}))\le D h+D\sigma-\delta/200
       =\left(9D-k/(6\cdot10^8)\right)h\le-kh/10^9 .
\]
For $h=0$ the original bounds on $X$ suffice. All Witt divisions
above use units of $W_{13}(K_\nu)$. The choice of $B$ depends only
on $f$ and $p$ and is independent of the row and the chain.
\end{proof}

\subsection{The second application and the contradiction}

\begin{proof}[Proof of Theorem~\ref{thm:main}]
Use the common $B$ of Lemma~\ref{lem:one-B}.
On $\mathcal T_1$ the test $Z=B(X^{(0)})^{10^9P}$ has weight $10^9DP<kP$
and $\log\nu(U_0^{kP}Z)\le0$ by $|U|_\nu\le h$.
By \eqref{eq:chain-out} and \eqref{eq:chain-specialization}, $B(x)=0$ in $K$,
where integer data are reduced modulo $p$.

In the fixed row divide $B$ by the monic $L=X_1+jX_3$ to write
\[
 B=L A+\sum_{i=0}^D\gamma_iX_2^i X_3^{D-i},\qquad
          \gamma=(\gamma_i)_{i=0}^D=\beta_j(B).
\]
Write $V^{(0)}=((V_i)_0)_i$, $W^{(0)}=((W_i)_0)_i$ and use the test
\[
           Y=\big(\gamma\cdot W^{(0)}-U'_0 A(X^{(0)})\big)^P .
\]
Its weight is at most $DP$. The last rows of \eqref{eq:system}
and \eqref{eq:division} imply
\[
 U_0^{kP}Y\simeq_{2D}(\lambda d)^\flat
       \big(\gamma\cdot V^{(0)}-U'_0B(X^{(0)})\big)^P+R^\flat Y .
\]
Replacing $L(X)^\flat Y$ costs logarithmic error at most $-kPh$
before multiplication by $(\lambda d)^\flat$. The term involving
$B$ has logarithmic norm at most $(\deg d+2-k/10^9)Ph\le0$.
We bounded the remainder after \eqref{eq:division}. For $V^{(0)}$
the premise of \eqref{eq:chain-test} gives, after division by $P$,
\[
 \big(k-D+14(\deg d+2)\big)\alpha+(\deg d+2)\xi
                         \le(k-1)\alpha+k\xi .
\]
Here $\log_t(d_{\rm int})+\log_t(q)$ cancels the deduction for
$\lambda$, and the short vector $v$ saves $D$. Both tests use
$\mathcal T_1$. Thus $\pi(Y)=(\gamma\cdot(\widetilde w_i)_i-uA(x))^P=0$,
and \eqref{eq:lifts} gives
\[
    \beta_j(B)\cdot v=uB(x)+q\big(\gamma\cdot(\widetilde w_i)_i-uA(x)\big)=0
                   \quad\text{in }K .
\]
This holds for every row of the chosen square submatrix.
Its determinant $\Delta_0$ is nonzero modulo $p$, contradicting
$B\ne0$. Thus $c<T_2(4.4\cdot10^{74})$. The remaining inequalities
follow from $4.4\cdot10^{74}<2^{248}$ and
$T_3(248)<T_3(65536)=T_7(1)=2\uparrow\uparrow7$.
\end{proof}

Under the stated assumptions one can now enumerate primitive positive
edge triples below the bound and test the four sums of squares in
\eqref{eq:cuboid}. The range is far beyond practical enumeration
(see \cite{deGreyGibbsHelm} for bounded search algorithms).
The argument does not decide the existence of a perfect cuboid.

\section*{AI Assistance}
OpenAI GPT-6.3 Astra Sol and OpenAI Codex assisted in exploring proof strategies,
deriving and checking intermediate estimates, and preparing the exposition.
The author is responsible for the mathematical content and the final presentation.

\end{document}